\documentclass[12 pt]{amsart}
\usepackage{mathrsfs}
\newtheorem{theorem}{Theorem}[section]
\newtheorem{lemma}[theorem]{Lemma}

\theoremstyle{definition}

\theoremstyle{remark}

\numberwithin{equation}{section}

\begin{document}

\title{Ramanujan's finite part method\\ and its applications to divergent series}

\author{Kiyoshi Sogo}
\email{sogo@icfd.co.jp}

\address{
Institute of Computational Fluid Dynamics, 1-16-5, Haramachi, Meguroku, 
Tokyo, 152-0011, Japan
}


\date{}



\begin{abstract}
Yet another method of finding a finite value from sum of divergent series is formulated according to Ramanujan, which is a kind 
of projection operator method using Euler-Maclaurin expansion. Together with many known results, several new formulas are obtained 
such as general expressions of Stieltjes constants in terms of Bernoulli numbers, and extensions of elliptic double series such as the 
Kronecker's first and second limit formulas.
\end{abstract}

\maketitle

%
%
\tableofcontents

%
%

\section{Introduction}
\setcounter{equation}{0}

In a recent paper \cite{Sogo_diary} the author discussed about computing sums of divergent series given in the entry 7 of Gauss's
diary \cite{Gauss_diary}. The method used there to obtain finite values from divergent series is based on 
the analytical continuation, which is analogous to the method used by Euler and Riemann. 

On the contrary, in this paper we wish to discuss on {\it another method} computing sums of divergent series, which was employed 
by Ramanujan \cite{Ramanujan, Candelpergher}. 
His method is to apply the Euler-Maclaurin expansion and to get the finite part from the expansion series. 
In other word it is a kind of {\it orthogonal projection operator method} that picks up a finite part from whole series, 
\begin{align}
&P=P_\text{F},\quad \text{while}\quad P_\text{D}+P_\text{F}+P_\text{C}=1,
\\
&\text{with}\quad P_\text{D}P_\text{F}=P_\text{F}P_\text{C}=P_\text{C}P_\text{D}=0,\quad \text{and}\quad 
P_\text{D,F,C}^2=P_\text{D,F,C},
\nonumber
\end{align}
where each subscript $\text{D, F}$ and $\text{C}$ stands for divergent, finite, and zero-convergent part.

To explain the idea, it will be suitable to employ a concrete example. The Stirling's formula is given by
\begin{align}
N!=N^N e^{-N}\sqrt{2\pi N}\cdot\left(1+\frac{1}{12N}+O(\frac{1}{N^2}) \right),\quad(N\gg 1)
\end{align}
which is rewritten in a summation form by
\begin{align}
\sum_{n=1}^N \log n =(N+\frac{1}{2})\log N -N+\log\sqrt{2\pi}+\frac{1}{12 N}+O\left(\frac{1}{N^3}\right),
\label{Stirling}
\end{align}
where the right hand side consists of three parts; the divergent part $(N+\frac{1}{2})\log N-N$, 
the finite constant part $\log\sqrt{2\pi}$, and the vanishing part $\frac{1}{12N}+O(\frac{1}{N^3})$, under $N\rightarrow\infty$ limit. 
According to Ramanujan, the finite part of the divergent series in the left hand side is given by the constant part, such that
\begin{align}
\text{Pf}\left(\sum_{n=1}^\infty \log n\right)=\log\sqrt{2\pi},
\label{log_n}
\end{align}
where the symbol $\text{Pf}$ (stands for {\it Partie finie} in French) is borrowed from the finite part of Hadamard 
for singular integrals \cite{Schwartz}, and from the similar usage in the book by Weil \cite{Weil_EK}. 
Because it is a kind of projections $P_\text{F}$, it has also a linearity property
\begin{align}
\text{Pf}\left(A+B\right)=\text{Pf}\left( A\right)+\text{Pf}\left( B\right),\quad 
\text{Pf}\left(c A\right)=c\ \text{Pf}\left( A\right),
\end{align}
with $c$ an arbitrary finite constant. We will give later an example related to this property which needs a careful treatment. 

Since the divergent series in \eqref{log_n} is expressed also by $-\zeta'(0)$, where $\zeta(s)$ is the Riemann zeta function 
\begin{align}
\zeta(s)=\sum_{n=1}^\infty \frac{1}{n^s},\quad \text{and}\quad -\zeta'(s)=\sum_{n=1}^\infty \frac{\log n}{n^s},
\label{Rzeta}
\end{align}
we can express \eqref{log_n} such as
\begin{align}
\text{Pf}\left(-\zeta'(0)\right)=\log\sqrt{2\pi},
\end{align}
which will be discussed later again. 

Up to now we have many examples getting finite values from divergent series obtained by {\it zeta function regularization method} by 
Riemann. The corresponding values obtained by Ramanujan's finite part method should have the same values, 
which will be confirmed in the next section. 
One of exceptions is the case of divergent series $\zeta(1)=\sum_{n=1}^\infty \frac{1}{n}$, for which we will have its finite part
\begin{align}
\text{Pf}\left(\sum_{n=1}^\infty \frac{1}{n} \right)=\text{Pf}\left(\zeta(1)\right)=\gamma=0.5772156649\cdots,
\end{align}
which is the Euler constant. Here the symbol $\text{Pf}$ to $\zeta(1)$ is necessary to make the equality hold, 
which will be discussed from another point of view in the next section, 
because Ramanujan's treatment looks different from Riemann's regularization method for this case. 

For the sake of completeness, here will be an appropriate place to remind of {\it zeta function regularization} mentioned above.  
It computes special zeta values 
outside of the convergence region $\text{Re}\ s>1$, by using functional equation of Riemann \cite{Riemann},\begin{align}
\zeta(1-s)=2\ (2\pi)^{-s}\cos\left(\frac{\pi s}{2}\right)\cdot\Gamma(s)\zeta(s),
\label{R_identity}
\end{align}
whose derivation is based on analytical continuation. 
For examples, we can obtain $\zeta(0)=-\frac{1}{2},\ \zeta(-1)=-\frac{1}{12},\ \zeta(-2)=0$, etc. by relating them with known 
converging zeta values of $\text{Re}\ s>1$. In this way, by using
\begin{align}
\zeta(2m)=\frac{(2\pi)^{2m}}{2\cdot(2m)!}\ B_m,
\end{align}
we have values of negative integers for $m=1,2,3,\cdots$, 
\begin{align}
\zeta(-2m)=0,\quad \zeta(1-2m)=(-1)^{m}\cdot\frac{B_{m}}{2m},
\label{RZ0}
\end{align}
where $B_m$'s are the Bernoulli numbers defined later in \S2.1. \\
And for the zeta derivatives of negative integers we have 
\begin{align}
&\zeta'(-2m)=(-1)^{m}\ \frac{(2m)!}{2\cdot (2\pi)^{2m}}\cdot\zeta(2m+1),
\label{RZ1}
\end{align}
for $m=1,2,3,\cdots$. On the contrary, general $\zeta'(1-2m)$ seems to have no such simple formula. 

\section{Finite part method of Ramanujan} 

\setcounter{equation}{0}

\subsection{Euler-Maclaurin expansion}\quad

Let us formulate the Euler-Maclaurin expansion, according to Weil's description \cite{Weil}, 
by finding a solution $S(x)$ of the following difference equation with a given $f(x)$
\begin{align}
S(x)-S(x-1)=f(x),
\label{DEQ}
\end{align}
where $f(x)$ is assumed infinitely differentiable. Before proceeding further, it should be noted that the solution $S(x)$ of \eqref{DEQ} 
has an arbitrariness of shifting $S(x)\rightarrow S(x)+\alpha$ with arbitrary constant $\alpha$, which is similar to an integration constant. 

If we write $D=d/dx$, we can express $S(x-1)=e^{-D} S(x)$, 
therefore we have a {\it formal solution}
\begin{align}
S(x)=(1-e^{-D})^{-1} f(x).
\label{deq}
\end{align}
Then by using the series expansion 
\begin{align}
\frac{t}{1-e^{-t}}=\sum_{n=0}^\infty \frac{b_n}{n!}\ t^n,
\label{BN}
\end{align}
whose coefficients are given by the Bernoulli numbers $B_m$'s,
\begin{align}
b_0=1,\ b_1=\frac{1}{2},\ b_{2m}=(-1)^{m-1} B_m,\ b_{2m+1}=0,\quad (m\geq 1)
\label{defB}
\end{align}
where the first few of $B_m$'s are given by
\begin{align}
B_1=\frac{1}{6},\ B_2=\frac{1}{30},\ B_3=\frac{1}{42},\ B_4=\frac{1}{30},\ B_5=\frac{5}{66},\ \cdots.
\end{align}
Here the pre-factor $(-1)^{m-1}$ in \eqref{defB} makes the sign of $B_m$'s all positive. 
In facts, they satisfy the recurrence relation
\begin{align}
B_1=\frac{1}{6},\quad (2m+1)\cdot B_m=\sum_{n=1}^{m-1}\binom{2m}{2n} B_{m-n}B_{n},\qquad (m\geq 2),
\end{align}
which confirms that all $B_m$'s are positive and rational.

Therefore we have
\begin{align}
\frac{1}{1-e^{-D}}=D^{-1}+\frac{1}{2}+\sum_{m=1}^\infty (-1)^{m-1}\frac{B_m}{(2m)!}\ D^{2m-1},
\end{align}
which implies from \eqref{deq}
\begin{align}
S(x)=&S(a)+\int_a^x f(x)dx+\frac{1}{2}\left(f(x)-f(a)\right)
\label{EM}
\\
&+\sum_{m=1}^\infty (-1)^{m-1}\frac{B_m}{(2m)!}\left(f^{(2m-1)}(x)-f^{(2m-1)}(a)\right),
\nonumber
\end{align}
where an integration constant is introduced to satisfy the equality at $x=a$. The value of $a$ can be set as $a=0$ 
usually, but it is better to set $a=1$ to avoid singularity for some cases such as $f(x)=x^{-1}$. 
The equality \eqref{EM} is one form of the Euler-Maclaulin formulas. 
In the next subsection we will use another form of the Euler-Maclaulin expansions. 

\subsection{Finite part method of Ramanujan}\quad

We can rewrite \eqref{EM} differently such that
\begin{theorem}
\begin{align}
\sum_{n=1}^N f(n)=&\int_a^N f(x)dx+\frac{1}{2}f(N)
\label{REM}
\\
&+C+\sum_{m=1}^\infty (-1)^{m-1}\frac{B_m}{(2m)!}f^{(2m-1)}(N),
\nonumber
\end{align}
where the constant term $C$, which is the finite part of Ramanujan, is determined by the initial (or boundary) 
condition with respect to $N$. 
\end{theorem}
Let us give some examples.\\
{\bf (Example 2.1)}\quad  The first one is the simplest case $f(x)=1$ and $a=0$. 
By setting $N=1$, the equality \eqref{REM} becomes
\begin{align}
1=1+\frac{1}{2}\cdot 1+C+0
\quad\Longrightarrow\quad C=-\frac{1}{2}.
\nonumber
\end{align}
For the sake of clarity, let us give the general equality \eqref{REM} explicitly,
\begin{align}
N=N+\frac{1}{2}\cdot 1+C+0,
\label{zetazero}
\end{align}
which implies again the constant $C=-\frac{1}{2}$, which is nothing but the zeta value $\zeta(0)=-\frac{1}{2}$, 
is necessary to make the equality holds. 
In other words we have
\begin{align}
\text{Pf}\left(\sum_{n=1}^\infty 1\right)=-\frac{1}{2}=\zeta(0). 
\end{align}
It should be noted that the term $\frac{1}{2}\cdot 1$ in the right hand side of \eqref{zetazero}, 
which comes from $\frac{1}{2}f(N)$, {\it is included in divergent part although it is actually finite}. 
In this way we can avoid an ambiguity of {\it constant part}, which is concerned with its uniqueness problem. 

\noindent
{\bf (Example 2.2)}\quad The next simplest example is the case $f(x)=x$ with $a=0$. By setting $N=1$ in both sides of \eqref{REM}, we find
\begin{align}
1=\frac{1}{2}+\frac{1}{2}\cdot 1+C+\frac{B_1}{2}\cdot 1
\quad\Longrightarrow\quad C=-\frac{1}{12},
\nonumber
\end{align}
since $B_1=\frac{1}{6}$ and $f'(x)=1$. Or we can write the equality \eqref{REM} such as
\begin{align}
\frac{1}{2}N(N+1)=\frac{N^2}{2}+\frac{1}{2}\cdot N+C+\frac{1/6}{2}\cdot 1
\quad\Longrightarrow\quad C=-\frac{1}{12}.
\end{align}
Therefore we have
\begin{align}
\text{Pf}\left(\sum_{n=1}^\infty n\right)=C=-\frac{1}{12}=\zeta(-1),
\end{align}
as it should be. \\
{\bf (Example 2.3)}\quad Similarly for $f(x)=x^2,\ a=0$, we have
\begin{align}
\text{Pf}\left(\sum_{n=1}^\infty n^2\right)=C=0=\zeta(-2),
\end{align}
because the equality \eqref{REM} becomes
\begin{align}
&\frac{1}{6}N(N+1)(2N+1)=\frac{N^3}{3}+\frac{1}{2}\cdot N^2+C+\frac{1/6}{2}\cdot 2N+0
\\
&\Longrightarrow\quad C=0,
\nonumber
\end{align}
since $f'(x)=2x,\ f^{(3)}(x)=0$. It should be noted that the result $\zeta(-2)=0$ is consistent with \eqref{RZ0} derived by the 
zeta regularization method.

\noindent
{\bf (Example 2.4)}\quad The next example is $f(x)={x}^{-1}$ and for this case setting $a=1$ is suitable. 
The equality \eqref{REM} becomes
\begin{align}
\sum_{n=1}^N\frac{1}{n}=\log N+\frac{1}{2}\cdot\frac{1}{N}+C+\frac{1/6}{2}\cdot\left(-\frac{1}{N^2}\right)
+O\left(\frac{1}{N^4}\right).
\label{gamma}
\end{align}
Therefore if we take $N\rightarrow\infty$ limit, since we know the fact
\begin{align}
\lim_{N\rightarrow\infty}\left(\sum_{n=1}^N\frac{1}{n}-\log N\right)=\gamma,
\end{align}
we can conclude from \eqref{gamma} our constant $C=\gamma$, and we have
\begin{align}
\text{Pf}\left(\sum_{n=1}^\infty \frac{1}{n}\right)=C=\gamma=\text{Pf}\left(\zeta(1)\right),
\label{Euler_gamma}
\end{align}
where it should be noted that the naked $\zeta(1)$ ({\it i.e.} without the symbol $\text{Pf}$) is divergent. 

Now let us consider different type series containing $\log n$. \\
{\bf (Example 2.5)}\quad 
The first is $f(x)=\log x$ which is the case of Stirling's formula mentioned before, 
where it is suitable to set $a=0$ again. Then the equality \eqref{REM} becomes
\begin{align}
\sum_{n=1}^N\log n=&\left(N\log N-N\right)+\frac{1}{2}\log N
\label{Nfactorial}
\\
&+C+\frac{1/6}{2}\cdot\frac{1}{N}+O\left(\frac{1}{N^3}\right),
\nonumber
\end{align}
since $f'(x)=1/x,\ f^{(3)}(x)=2/x^3$. 
By comparing this with \eqref{Stirling}, we can conclude $C=\log\sqrt{2\pi}$, and we have
\begin{align}
\text{Pf}\left(\sum_{n=1}^\infty \log n\right)=C=\log\sqrt{2\pi}=\text{Pf}\left(-\zeta'(0)\right),
\label{zetaprime0}
\end{align}
where we used the latter of \eqref{Rzeta},
\begin{align}
-\zeta'(s)=\sum_{n=1}^\infty \frac{\log n}{n^s}.
\nonumber
\end{align}
We can drop $\text{Pf}$ symbol in the right hand side of \eqref{zetaprime0} because the value of $-\zeta'(0)$ 
has the same finite value by {\it zeta function regularization}.

\noindent
{\bf (Example 2.6)}\quad The next example is the case $f(x)=\frac{\log x}{x}$ and $a=1$. The equality \eqref{REM} becomes
\begin{align}
\sum_{n=1}^N\frac{\log n}{n}=&\frac{1}{2}\ (\log N)^2+\frac{1}{2}\cdot\frac{\log N}{N}
\\
&+C+\frac{1/6}{2}\left(\frac{1}{N^2}-\frac{\log N}{N^2}\right)+\cdots.
\nonumber
\end{align}
Therefore we have
\begin{align}
\text{Pf}\left(\sum_{n=1}^\infty \frac{\log n}{n}\right)=C=\gamma_1=\text{Pf}\left(-\zeta'(1)\right),
\label{logn_n}
\end{align}
where $\gamma_1$ is the first of Stieltjes constants defined by
\begin{align}
\zeta(s)=\frac{1}{s-1}+\sum_{n=0}^\infty (-1)^n \frac{\gamma_n}{n!}\ (s-1)^n,
\label{Stieltjes}
\end{align}
where the ground constant $\gamma_0=\gamma$ is the Euler constant. The next coefficient $\gamma_1=-0.0728158454\cdots$, 
is our finite part $C$ of divergent series $\sum \frac{\log n}{n}=-\zeta'(1)$. 
We will discuss on other Stieltjes constants later in \S 3. 

\noindent
{\bf (Example 2.7)}\quad 
The last example is a little bit technical one. Let $f(x)=x\log x-x$ and $a=0$, then \eqref{REM} becomes
\begin{align}
\sum_{n=1}^N\left(n\log n-n\right)&=\int_0^N(x\log x-x)dx+\frac{1}{2}\cdot(N\log N-N)
\\
&+C+\frac{1/6}{2}\cdot \log N-\frac{1/30}{24}\cdot\left(-\frac{1}{N^2}\right)+\cdots.
\nonumber
\end{align}
Then the finite part $C$ is given by
\begin{align}
\text{Pf}\left(\sum_{n=1}^\infty(n\log n-n)\right)=C=
\log A=-\zeta'(-1)-\zeta(-1),
\label{logA}
\end{align}
where $A=1.2824271291\cdots$ (or $\log A=0.248754\cdots$) is the Glaisher (and Kinkelin) constant, which will be also discussed later. 
\\

Thus far we have considered seven examples, which coincide with the known special zeta values except $\zeta(1)$ case.
Although they might be seen accidental and miraculous, such is the finite part method of Ramanujan. 
By now we have {\it no proof of general equivalence} between ordinary zeta function regularization and finite part method of Ramanujan. 
Hence at present we have to examine every each known results of zeta values can be derived also by Ramanujan's method.

\subsection{Finite part of divergent alternating series}\quad

Let us examine other type series, {\it i.e.}, alternating series.

\noindent
{\bf (Example 2.8)}\quad 
\begin{align}
\sum_{n=1}^{2N} (-1)^{n-1}\log n&=\log\left(\frac{1\cdot 3\cdot \cdots (2N-1)}{2\cdot 4\cdot \cdots (2N)}\right)
\\
&=\log\left((2N)!\right)-2N\log 2-2\log(N!).
\nonumber
\end{align}
One might think that by use of \eqref{log_n} twice we can conclude 
\begin{align}
&\text{Pf}\left(\sum_{n=1}^\infty (-1)^{n-1}\log n\right)
\nonumber
\\&\qquad=
\text{Pf}\left(\lim_{N\rightarrow\infty}\left\{\log((2N)!)-2N\log 2-2\log(N!)\right\}\right)
\nonumber 
\\
&\qquad=\log\sqrt{2\pi}-0-2\log\sqrt{2\pi}=-\log\sqrt{2\pi},
\nonumber
\end{align}
which is however incorrect. This is the case to be treated carefully that was mentioned before with respect to 
the linearity of $\text{Pf}$. 

The correct value is given by
\begin{align}
\text{Pf}\left(\sum_{n=1}^\infty (-1)^{n-1}\log n\right)=-\frac{1}{2}\log\left(\frac{\pi}{2}\right),
\label{Alogn}
\end{align}
which is (13.17.5) of Hardy's book. \cite{Hardy}

Let us derive \eqref{Alogn}. For this purpose it is useful to introduce
\begin{align}
\zeta_F(s)=\sum_{n=1}^\infty \frac{(-1)^{n-1}}{n^s}=\frac{1}{\Gamma(s)}\int_0^\infty \frac{x^{s-1}}{e^x+1}\ dx,
\label{FermiNumber}
\end{align}
which is related with Riemann $\zeta(s)$ by
\begin{align}
\zeta_F(s)=\left(1-2^{1-s}\right)\cdot\zeta(s).
\label{F2B}
\end{align}
This can be derived by using the equality
\begin{align}
\frac{1}{e^x+1}=\frac{1}{e^x-1}-\frac{2}{e^{2x}-1},
\end{align} 
within the integration.

The suffix $F$ of $\zeta_F(s)$ stands for the Fermi statistics, while the original Riemann's $\zeta(s)$ is for the Bose statistics
\begin{align}
\zeta(s)=\frac{1}{\Gamma(s)}\int_0^\infty \frac{x^{s-1}}{e^x-1}\ dx. 
\nonumber
\end{align}
Therefore we have
\begin{align}
-\zeta_F'(s)=\sum_{n=1}^\infty (-1)^{n-1}\frac{\log n}{n^s},
\end{align}
and we can express this, by using \eqref{F2B}, in terms of $\zeta(s),\ \zeta'(s)$, by
\begin{align}
\zeta_F'(s)=(\log2)\cdot 2^{1-s}\cdot\zeta(s)+(1-2^{1-s})\cdot\zeta'(s).
\end{align}
Hence we have finally
\begin{align}
\text{Pf}\left(\sum_{n=1}^\infty (-1)^{n-1}\log n\right)&=-\zeta_F'(0)
=-2\log 2\cdot\zeta(0)+\zeta'(0)
\\
&=-\frac{1}{2}\log\left(\frac{\pi}{2}\right),
\nonumber
\end{align}
because
\begin{align}
\zeta(0)=-\frac{1}{2},\quad\text{and}\quad \zeta'(0)=-\log\sqrt{2\pi},
\nonumber
\end{align}
which are obtained before. 

\noindent
{\bf (Example 2.9)}\quad Let us consider another alternating series 
\begin{align}
\sum_{n=1}^\infty (-1)^{n-1} \frac{\log n}{n},
\end{align}
which is nothing but $-\zeta_F'(1)$. Since $\zeta_F(s)$ near $s=1$ is given by
\begin{align}
\zeta_F(s)&=(1-2^{1-s})\cdot\zeta(s)
\label{log2}
\\
&=\left[(s-1)\log 2-\frac{1}{2}(s-1)^2(\log 2)^2+\cdots\right]
\nonumber \\
&\quad\times\left[\frac{1}{s-1}+\gamma-\gamma_1(s-1)+\cdots\right]
\nonumber
\\
&=\log 2+(s-1)\left[\gamma\log 2-\frac{1}{2}(\log 2)^2\right]+O\left((s-1)^2\right),
\nonumber
\end{align}
which implies
\begin{align}
&\text{Pf}\left(\sum_{n=1}^\infty (-1)^{n-1}\frac{\log n}{n}\right)=\text{Pf}\left(-\zeta_F'(1)\right)
\\
&\qquad=\frac{1}{2}(\log 2)^2-\gamma\log 2=-0.1598689037\cdots,
\nonumber
\end{align}
where the symbol $\text{Pf}$ is unnecessary actually because the series is convergent. 
The first term $\log 2$ in the last line of \eqref{log2} implies the well known fact
\begin{align}
\zeta_F(1)=1-\frac{1}{2}+\frac{1}{3}-\frac{1}{4}+\cdots=\int_0^1\frac{dy}{1+y}=\log 2,
\end{align}
where a variable transformation $y=e^{-x}$ is used in \eqref{FermiNumber}.

\section{Some constants expressed by Bernoulli numbers}

\subsection{Expression of $\zeta(s)$ in terms of Bernoulli numbers}\quad\\

\begin{theorem}
We can rewrite Riemann's $\zeta(s)$ such that
\begin{align}
\zeta(s)&=\frac{1}{\Gamma(s)}\int_0^\infty\frac{x^{s-1}}{e^x-1}\ dx
=\frac{1}{\Gamma(s)}\int_0^\infty\frac{x^{s-1}e^{-x}}{1-e^{-x}}\ dx
\label{zeta_exp}
\\
&=\frac{1}{\Gamma(s)}\sum_{n=0}^\infty\frac{b_n}{n!}\int_0^\infty x^{s+n-2}e^{-x}\ dx
=\sum_{n=0}^\infty \frac{b_n}{n!}\cdot\frac{\Gamma(s+n-1)}{\Gamma(s)}
\nonumber \\
&=\frac{1}{s-1}+\frac{1}{2}+\sum_{m=1}^\infty (-1)^{m-1}\frac{B_m}{(2m)!}\cdot (s)_{2m-1}.
\nonumber
\end{align}
\end{theorem}
\noindent
Here we used \eqref{BN} with $b_0=1,\ b_1=\frac{1}{2},\ b_{2m}=(-1)^{m-1}B_m,\ b_{2m+1}=0$, 
and properties of Gamma functions 
\begin{align}
\frac{\Gamma(s-1)}{\Gamma(s)}=\frac{1}{s-1},\quad \frac{\Gamma(s+2m-1)}{\Gamma(s)}=(s)_{2m-1},
\end{align}
where $(s)_k=\Gamma(s+k)/\Gamma(s)$ is the Pochhammer symbol defined for integers $k=0, 1, 2,\cdots$, by
\begin{align}
(s)_0=1,\quad (s)_k=s(s+1)\cdots(s+k-1),\quad (k\geq 1).
\end{align}
By the way, it should be noted that the Pochhammer symbol with non-integer $k$ may be defined conversely by $(s)_k=\Gamma(s+k)/\Gamma(s)$. 
The formula \eqref{zeta_exp} shows explicitly that $\zeta(s)$ is an entire function of complex variable 
$s$ with a simple pole at $s=1$. 

By comparing \eqref{zeta_exp} with \eqref{Stieltjes}, we have, by setting $s=1$,
\begin{align}
\gamma=\frac{1}{2}+\sum_{m=1}^\infty (-1)^{m-1}\frac{B_m}{2m},
\label{GbyB}
\end{align}
where the property $(1)_{2m-1}=(2m-1)!$ is used. This formula was given already as (13.10.5) of Hardy's book.\cite{Hardy} 
We note that the formula \eqref{GbyB} can be derived directly by the integral representation of Euler constant
\begin{align}
\gamma=\int_0^\infty e^{-x}\ x^{-1}\left(\frac{x}{1-e^{-x}}-1\right)\ dx.
\end{align}
Similar integral representations of other constants will be shown later.

\noindent
{\bf (Example 3.1)}\quad Other interesting formulas are obtained by setting $s=2$ and $s=3$,
\begin{align}
\begin{split}
&\zeta(2)=1+\frac{1}{2}+\sum_{m=1}^\infty (-1)^{m-1}B_m,
\\
&\zeta(3)=1+\sum_{m=1}^\infty (-1)^{m-1}\left(m+\frac{1}{2}\right)\cdot B_m,
\end{split}
\end{align}
since $(2)_{2m-1}=(2m)!$ and $(3)_{2m-1}=(2m+1)!/2$. 
Thus we find that especially $\zeta(2)=\pi^2/6$, being an irrational number, is given by an infinite alternating sum 
of rational numbers.

Such expressions by Bernoulli numbers are very remarkable, 
even though they are not numerically convenient because the expansion is {\it semi-convergent or asymptotic}  
due to the increasing behavior of Bernoulli numbers, 
which is caused by complex poles at $t=2n\pi\sqrt{-1}\ (n=\pm 1,\pm 2,\cdots)$ in \eqref{BN}.

Now we can apply \eqref{zeta_exp} to {\it divergent cases} $\zeta(-s)$ for $s>0$. 
The Euler-Maclaurin expansion for this case is given by
\begin{align}
\sum_{n=1}^N n^s=\frac{N^{s+1}}{s+1}+\frac{1}{2}N^s+C+\frac{B_1}{2!}\cdot sN^{s-1}-\frac{B_2}{4!}\cdot s(s-1)(s-2)N^{s-3}+\cdots,
\nonumber
\end{align}
from which the finite part $C$ of $\zeta(-s)$ is given by setting $N=1$, 
\begin{align}
C=\text{Pf}\left(\zeta(-s)\right)=\frac{1}{2}-\frac{1}{s+1}+\sum_{m=1}^\infty (-1)^{m-1}\frac{B_m}{(2m)!}\cdot(-s)_{2m-1},
\end{align}
where we set $(-s)_k=(-s)(-s+1)\cdots(-s+k-1)$, and which is nothing but \eqref{zeta_exp} replacing $s\rightarrow -s$.

The simplest example will be $\zeta(-2)$ given by
\begin{align}
\text{Pf} \left(\zeta(-2)\right)=\frac{1}{2}-\frac{1}{3}+\frac{B_1}{2}\cdot(-2)=0,\qquad \left(B_1=1/6\right)
\end{align}
which agrees with \eqref{RZ0}. We used $(-k)_n=0$ for integers $k,\ n$ of $k+1\leq n$.

\noindent
{\bf (Example 3.2)}\quad Let us give another example, the value of $\zeta(-\frac{1}{2})$ is computed as
\begin{align}
C&=\text{Pf}\left(\sum_{n=1}^\infty \sqrt{n}\right)
=\frac{1}{2}-\frac{2}{3}-\frac{1/6}{2!}\cdot\frac{1}{2}+\frac{1/30}{4!}\cdot \frac{3}{8}-\cdots
\nonumber
\end{align}
which gives the value $C=-0.207813\cdots$ by summing only the shown four terms in the right hand side. 
On the other hand, the Riemann regularization method 
gives
\begin{align}
\zeta(-\frac{1}{2})=-\frac{\zeta(\frac{3}{2})}{4\pi}=-0.2078862249\cdots,
\end{align}
which agrees well.

\subsection{Some constants expressed by Bernoulli numbers}\quad

Let us give expressions of several constants in terms of Bernoulli numbers, some of which appeared already before.

\noindent
{\bf (Example 3.3)}\quad  $\gamma=\text{Pf}(\zeta(1))$ in \eqref{Euler_gamma}.
\begin{align}
\gamma&=\int_0^\infty\ e^{-x}\ x^{-1}\left(\frac{x}{1-e^{-x}}-1\right)dx
\\
&=\int_0^\infty e^{-x}\left(\frac{1}{2}+\sum_{m=1}^\infty (-1)^{m-1}\frac{B_m}{(2m)!}x^{2m-1}\right) dx
\nonumber \\
&=\frac{1}{2}+\sum_{m=1}^\infty (-1)^{m-1}\frac{B_m}{2m}
=\frac{1}{2}+\frac{B_1}{2}-\frac{B_2}{4}+\frac{B_3}{6}-\cdots,
\nonumber
\end{align}
which was already stated as \eqref{GbyB} in the previous subsection.

\noindent
{\bf (Example 3.4)}\quad $\log\sqrt{2\pi}=\text{Pf}\left(-\zeta'(0)\right)$ in \eqref{zetaprime0}.
\begin{align}
\log\sqrt{2\pi}&=1-\int_0^\infty e^{-x}\ x^{-2}\left[\frac{x}{1-e^{-x}}-\left(1+\frac{x}{2}\right)\right] dx
\\
&=1-\int_0^\infty e^{-x} \left(\sum_{m=1}^\infty (-1)^{m-1}\frac{B_m}{(2m)!}\ x^{2m-2}\right) dx
\nonumber \\
&=1-\frac{B_1}{2\cdot 1}+\frac{B_2}{4\cdot 3}-\frac{B_3}{6\cdot 5}+\frac{B_4}{8\cdot 7}-\cdots.
\nonumber
\end{align}
This expression was given as (13.11.12) of Hardy's book. \cite{Hardy}

\noindent
{\bf (Example 3.5)}\quad $\log A$ in \eqref{logA} is expressed by
\begin{align}
\log A&=\frac{1}{4}+\int_0^\infty e^{-x}\ x^{-3}\left[\frac{x}{1-e^{-x}}-\left(1+\frac{x}{2}+\frac{B_1}{2}x^2\right)\right]\ dx
\\
&=\frac{1}{4}-\frac{B_2}{4\cdot 3\cdot 2}+\frac{B_3}{6\cdot 5\cdot 4}-\frac{B_4}{8\cdot 7\cdot 6}+\cdots,
\nonumber
\end{align}
which is an expression for the Glaisher-Kinkelin constant in terms of Bernoulli numbers. 

Although we related it with $-\zeta'(-1)-\zeta(-1)$, we know its another relation with $-\zeta'(2)$,
\begin{align}
\sum_{n=1}^\infty \frac{\log n}{n^2}=-\zeta'(2)=\frac{\pi^2}{6}\left(12\log A-\gamma-\log 2\pi\right).
\end{align}
It is amusing that all three constants above are in the right hand side together, and we have here a strange equality
\begin{align}
\frac{\zeta'(2)}{\zeta(2)}=\zeta(1)-2\zeta'(0)+12\zeta(-1)+12\zeta'(-1),
\end{align}
where we dropped the symbol $\text{Pf}$ for the brevity. 

It is also interesting to recognize that these three constants have the same systematic structure in the integration parts. 
Hence here arises a question what are the constants having the consecutive integrals of the form
\begin{align}
I_4&=\int_0^\infty e^{-x}\ x^{-4}\left[\frac{x}{1-e^{-x}}-\left(1+\frac{x}{2}+\frac{B_1}{2}x^2-\frac{B_2}{4!}x^4\right)\right]\ dx
\\
&=\frac{B_3}{6\cdot 5\cdot 4\cdot 3}-\frac{B_4}{8\cdot 7\cdot 6\cdot 5}+\frac{B_5}{10\cdot 9\cdot 8\cdot 7}-\cdots,
\nonumber
\end{align}
and
\begin{align}
I_5&=\int_0^\infty e^{-x}\ x^{-5}\left[\frac{x}{1-e^{-x}}-\left(1+\frac{x}{2}+\frac{B_1}{2}x^2-\frac{B_2}{4!}x^4+\frac{B_3}{6!}x^6\right)\right]\ dx,
\\
&=-\frac{B_4}{8\cdot 7\cdot 6\cdot 5\cdot 4}+\frac{B_5}{10\cdot 9\cdot 8\cdot 7\cdot 6}-\frac{B_6}{12\cdot 11\cdot 10\cdot 9\cdot 8}
+\cdots,
\nonumber
\end{align}
and so on. Unfortunately the author has no answer to these questions.  

\subsection{Stieltjes constants expressed by Bernoulli numbers}\quad

It is suitable to rewrite \eqref{zeta_exp} for a while in this subsection such that
\begin{align}
\zeta(s)=\frac{1}{s-1}+\sum_{n=1}^\infty \frac{b_n}{n!}\ (s)_{n-1},
\label{zeta_exp_new}
\end{align}
although actually $b_3=b_5=\cdots=0$, such as
\begin{align}
b_1=\frac{1}{2},\quad b_{2m}=(-1)^{m-1}B_m,\quad b_{2m+1}=0,\quad (m=1,2,3,\cdots), 
\nonumber
\end{align}
where $B_m$'s are all positive. 

Although the Stieltjes constants were defined usually by \eqref{Stieltjes}, 
we wish to introduce different simpler notation
\begin{align}
\zeta(s)=\frac{1}{s-1}+c_0+\sum_{n=1}^\infty \frac{c_n}{n!}\ (s-1)^n,
\label{StieltjesNew}
\end{align}
and call them also Stieltjes constants. The reason is because the sign of $\gamma_n$'s seems not to have such simple  
sign rule as $B_m$'s having alternating rule $b_{2m}=(-1)^{m-1} B_m$ with positive $B_m$. 

It is easy to obtain $\gamma_n$ from $c_n$ because of the relation 
\begin{align}
\gamma_n=(-1)^n c_n,\qquad (n=0,1,2,\cdots)
\label{g_s}
\end{align}
while especially $c_0=\gamma_0=\gamma$ is the Euler constant.

From \eqref{zeta_exp_new} and \eqref{StieltjesNew} we have an equality
\begin{align}
\zeta(s)-\frac{1}{s-1}&=c_0+\sum_{n=1}^\infty \frac{c_n}{n!}\ (s-1)^n
\\
&=\frac{1}{2}+\sum_{n=2}^\infty \frac{b_n}{n!}\ (s)_{n-1},
\nonumber
\end{align}
therefore $c_n$ can be obtained by $n$-th derivative value at $s=1$ of the last line in the right hand side. 

\noindent
{\bf (Example 3.6)}\quad The first one is, by using $(1)_{n-1}=(n-1)!$, 
\begin{align}
c_0=\gamma=\frac{1}{2}+\sum_{n=2}^\infty \frac{b_n}{n}
=\frac{1}{2}+\sum_{m=1}^\infty (-1)^{m-1}\frac{B_m}{2m},
\end{align}
which was derived already in \eqref{GbyB}. The next one is 

\begin{align}
c_1&=-\gamma_1=\sum_{n=1}^\infty \frac{b_n}{n}\cdot Z_1(n-1)=\sum_{m=1}^\infty (-1)^{m-1}\frac{B_m}{2m}\cdot Z_1(2m-1)
\\
&=\frac{B_1}{2}\cdot 1-\frac{B_2}{4}\cdot\frac{11}{6}+\frac{B_3}{6}\cdot\frac{137}{60}-\frac{B_4}{8}\cdot\frac{363}{140}+\cdots,
\nonumber
\end{align}
where $Z_1(0)=0$ because $\frac{d}{ds} (s)_0=\frac{d}{ds} 1=0$, and $Z_1(k)$ is the harmonic sum, 
that is $n=1$ case of general $n$-th inverse power sums
\begin{align}
Z_n(k)=\sum_{j=1}^{k}\frac{1}{j^n},\qquad (n=1,2,3,\cdots).
\end{align}
We have used here the notation $Z_n$, not $H_n$ to avoid confusion with the preceding Hurwitz numbers having the notation $H_n$. 
It might be called {\it finite sum of $\zeta(n)$} because $Z_n(\infty)=\zeta(n)$.

To derive this we use
\begin{align}
\frac{(s)_k'}{(s)_k}=\frac{d}{ds} \log\ (s)_k=\sum_{j=0}^{k-1} \frac{d}{ds} \log\ (s+j)=\sum_{j=0}^{k-1} \frac{1}{s+j},
\end{align}
and then by setting $s=1$ we have
\begin{align}
\left( \frac{d}{ds}\ (s)_k \right)_{s=1}=(1)_k\cdot \sum_{j=1}^k \frac{1}{j}=k!\cdot Z_1(k).
\label{first}
\end{align}

To proceed further, we have to construct a general formula for $D_n$ defined by
\begin{align}
k!\cdot D_n(k)=\left(\frac{d^n}{ds^n}\ (s)_k \right)_{s=1},\quad (s)_k=s(s+1)\cdots(s+k-1),
\end{align}
where $D_1(k)=Z_1(k)$ of \eqref{first}.

Obviously we need only $D_n(k)$ of $k\geq n$, because $D_n(k)=0$ when $n>k$, because $(s)_k$ is $k$-th power polynomial of $s$. 
For the sake of brevity let us write $S_k=(s)_k,\ L_k=\log\ (s)_k$, then we have
\begin{align}
S_k'=S_k\cdot L_k'\quad\text{or}\quad
S_k^{(1)}=S_k\cdot L_k^{(1)}. 
\end{align}
By differentiating both sides repeatedly, we have
\begin{align}
\begin{split}
&S_k^{(2)}=S_k\cdot L_k^{(2)}+S_k^{(1)}\cdot L_k^{(1)},
\\
&S_k^{(3)}=S_k\cdot L_k^{(3)}+2 S_k^{(1)}\cdot L_k^{(2)}+S_k^{(2)}\cdot L_k^{(1)},
\\
&S_k^{(4)}=S_k\cdot L_k^{(4)}+3 S_k^{(1)}\cdot L_k^{(3)}+3 S_k^{(2)}\cdot L_k^{(2)}+S_k^{(3)}\cdot L_k^{(1)},
\end{split}
\end{align}
and so on. Then by setting $s=1$, we obtain
\begin{align}
\begin{split}
&\left( S_k^{(1)}\right)_{s=1}=k!\cdot Z_1,
\\
&\left( S_k^{(2)}\right)_{s=1}=k!\cdot \left(Z_1^2-Z_2\right),
\\
&\left( S_k^{(3)}\right)_{s=1}=k!\cdot\left(Z_1^3-3Z_1Z_2+2Z_3\right),
\\
&\left( S_k^{(4)}\right)_{s=1}=k!\cdot\left(Z_1^4+3 Z_2^2-6Z_1^2Z_2+8Z_1Z_3-6Z_4 \right),
\end{split}
\end{align}
where $Z_n$'s are introduced as $n$-th inverse power sum
\begin{align}
Z_n=Z_n(k)=\sum_{j=1}^k \frac{1}{j^n},
\nonumber
\end{align}
where we may omit $k$ from $Z_n(k)$ as in the left hand side if not confusion. 
Here we used
\begin{align}
\begin{split}
&L_k^{(2)}=-\sum_{j=0}^{k-1} \frac{1}{(s+j)^2},\quad
L_k^{(3)}=+2\ \sum_{j=0}^{k-1}\frac{1}{(s+j)^3},
\\
&L_k^{(4)}=-3!\ \sum_{j=0}^{k-1}\frac{1}{(s+j)^4},\quad
L_k^{(5)}=+4!\ \sum_{j=0}^{k-1}\frac{1}{(s+j)^5},
\end{split}
\end{align}
which gives $-Z_2,\ +2Z_3,\ -3! Z_4,\ +4! Z_5$ respectively if we set $s=1$. 

It is interesting to notice the {\it determinant expression rule}
\begin{align}
\begin{split}
D_2&=Z_1^2-Z_2=\left|\begin{array}{cc}
Z_1&Z_2\\
1&Z_1\end{array}\right|,
\\
D_3&=Z_1^3-3Z_1Z_2+2Z_3=\left|\begin{array}{ccc}
Z_1&Z_2&Z_3\\
1&Z_1&Z_2\\
0&2&Z_1\end{array}\right|,
\\
D_4&=Z_1^4+3 Z_2^2-6Z_1^2Z_2+8Z_1Z_3-6Z_4
\\
&=\left|\begin{array}{cccc}
Z_1&Z_2&Z_3&Z_4\\
1&Z_1&Z_2&Z_3\\
0&2&Z_1&Z_2\\
0&0&3&Z_1\end{array}\right|,
\end{split}
\end{align}
which will help us to get subsequent formulas easily. 

In this way, we have finally
\begin{align}
\begin{split}
c_2&=\gamma_2=\sum_{n=3}^\infty \frac{b_n}{n}\cdot D_2(n-1)
\\
&=\sum_{m=2}^\infty (-1)^{m-1}\frac{B_m}{2m}\cdot D_2(2m-1)
\\
&=-\frac{B_2}{4}\cdot 2+\frac{B_3}{6}\cdot\frac{15}{4}-\frac{B_4}{8}\cdot\frac{469}{90}+\cdots,
\\
c_3&=-\gamma_3=\sum_{n=4}^\infty \frac{b_n}{n}\cdot D_3(n-1)
\\
&=\sum_{m=2}^\infty (-1)^{m-1}\frac{B_m}{2m}\cdot D_3(2m-1),
\\
&=-\frac{B_2}{4}\cdot 1+\frac{B_3}{6}\cdot\frac{17}{4}-\frac{B_4}{8}\cdot\frac{967}{120}+\cdots,
\end{split}
\end{align}
where we used $D_2(k)=Z_1(k)^2-Z_2(k)$ and $D_3(k)=Z_1(k)^3-3Z_1(k)Z_2(k)+2Z_3(k)$ for $k=2m-1$. \\

In conclusion we have the following theorem for the Stieltjes constants expressed by the Bernoulli constants.

\begin{theorem}\quad 
We have general formulas for the Stieltjes constants
\begin{align}
\begin{split}
&c_{2n}=+\gamma_{2n}=\sum_{m=n+1}^\infty (-1)^{m-1}\frac{B_m}{2m}\cdot D_{2n}(2m-1),
\\
&c_{2n+1}=-\gamma_{2n+1}=\sum_{m=n+1}^\infty (-1)^{m-1}\frac{B_m}{2m}\cdot D_{2n+1}(2m-1),
\end{split}
\end{align}
with $n=1,2,3,\cdots$.
\end{theorem}

It is amusing to notice that the relationship between $D_n$'s and $Z_m$'s is similar to the relationship  
between cumulants and moments in the probability theory. 
See also \cite{Sogo_CH} by the author in which the same relations are applied to computing Campbell-Hausdorff formulas. 

\subsection{Expressions including Bernoulli polynomials}\quad

Let us quote a remarkable formula from Weil's book, chapt.VII \S 4 eq.(6) of \cite{Weil}, that is
\begin{align}
\sum_{\mu=-\infty}^\infty \frac{e(-\mu y)}{x+\mu}=2\pi i\cdot\frac{e(xy)}{e(x)-1},\quad(0<y<1)
\label{Bel}
\end{align}
where $e(x)=\text{exp}(2\pi i x)$ as usual. 
As Weil mentions there, the right hand side is essentially 
the generating function of Bernoulli polynomials $b_n(y)$, by setting $2\pi i x\rightarrow x$,
\begin{align}
\frac{e^{xy}}{e^x-1}=\sum_{n=0}^\infty b_n(y)\cdot\frac{x^{n-1}}{n!},
\end{align}
where the first few polynomials are
\begin{align}
\begin{split}
&b_0(y)=1,\quad b_1(y)=y-\frac{1}{2},\quad b_2(y)=y^2-y+\frac{1}{6},
\\
&b_3(y)=y^3-\frac{3}{2}\ y^2+\frac{1}{2}\ y,\quad 
b_4(y)=y^4-2y^3+y^2-\frac{1}{30},\quad \cdots.
\end{split}
\end{align}
It should be noted that $b_1(0)=-\frac{1}{2},\ b_2(0)=\frac{1}{6}=B_1,\ b_3(0)=0,\ b_4(0)=-\frac{1}{30}=-B_2$, in general,  
$b_{2n+1}(0)=0,\ b_{2n}(0)=(-1)^n B_n,\ (n\geq 1)$.
 
We can rewrite \eqref{Bel} such that
\begin{align}
\sum_{\mu=-\infty}^\infty \frac{e^{-2\pi i \mu y}}{x+\mu}&=2\pi i\sum_{n=0}^\infty b_n(y)\cdot \frac{(2\pi i x)^{n-1}}{n!}
\label{Bel_2pi}
\\
&=\frac{1}{x}+\sum_{n=1}^\infty (2\pi i)^n\ b_n(y)\cdot\frac{x^{n-1}}{n!}.
\nonumber
\end{align}
Writing the left hand side also as
\begin{align}
\frac{1}{x}+\sum_{m=1}^\infty \left(\frac{e^{-2\pi i m y}}{x+m}+\frac{e^{+2\pi i m y}}{x-m}\right),
\nonumber
\end{align}
and comparing each power of $x^n$ in both sides by using
\begin{align}
\frac{1}{m+x}=\sum_{n=0}^\infty (-1)^n\ \frac{x^n}{m^{n+1}},\quad \frac{1}{m-x}=\sum_{n=0}^\infty \frac{x^{n}}{m^{n+1}}, 
\quad (|x|<1)
\nonumber
\end{align}
we have the following theorem.

\begin{theorem}
\begin{align}
&\sum_{\mu=1}^\infty \frac{\cos(2\pi \mu y)}{\mu^{2m}}=+\frac{(-1)^m}{2}\cdot\frac{(2\pi)^{2m}}{(2m)!}\cdot b_{2m}(y),
\\
&\sum_{\mu=1}^\infty \frac{\sin(2\pi \mu y)}{\mu^{2m+1}}=-\frac{(-1)^m}{2}\cdot\frac{(2\pi)^{2m+1}}{(2m+1)!}\cdot b_{2m+1}(y).
\end{align}
\end{theorem}

Substituting special values for $y$ we can obtain many known results such as
\begin{align}
\zeta(2m)&=\sum_{\mu=1}^\infty \frac{1}{\mu^{2m}}=\frac{(-1)^m}{2}\cdot\frac{(2\pi)^{2m}}{(2m)!}\cdot b_{2m}(0)
\\
&=\frac{1}{2}\cdot\frac{(2\pi)^{2m}}{(2m)!}\cdot B_m,
\nonumber
\end{align}
for $y=0$, and by setting $y=\frac{1}{2}$ we have
\begin{align}
\zeta_F(2m)&=\sum_{\mu=1}^\infty \frac{(-1)^{\mu-1}}{\mu^{2m}}=-\frac{(-1)^{m}}{2}\cdot\frac{(2\pi)^{2m}}{(2m)!}\cdot 
b_{2m}\left(\frac{1}{2}\right)
\\
&=(1-2^{1-2m})\cdot\zeta(2m),
\nonumber
\end{align} 
from which we obtain a relation
\begin{align}
b_{2m}\left(\frac{1}{2}\right)=(2^{1-2m}-1)\cdot b_{2m}(0),
\end{align}
which can be verified directly for each $m$. 

Further by substituting $y=\frac{1}{4}$, we have
\begin{align}
&\sum_{\mu=0}^\infty \frac{(-1)^\mu}{(2\mu+1)^{2m+1}}=-\frac{(-1)^m}{2}\cdot\frac{(2\pi)^{2m+1}}{(2m+1)!}\cdot 
b_{2m+1}\left(\frac{1}{4}\right).
\end{align}
which gives less known results like
\begin{align}
\begin{split}
&1-\frac{1}{3}+\frac{1}{5}-\frac{1}{7}+\cdots=\frac{\pi}{4},
\\
&1-\frac{1}{3^3}+\frac{1}{5^3}-\frac{1}{7^3}+\cdots=\frac{\pi^3}{32},
\\
&1-\frac{1}{3^5}+\frac{1}{5^5}-\frac{1}{7^5}+\cdots=\frac{3\pi^5}{1536}
\\
&1-\frac{1}{3^7}+\frac{1}{5^7}-\frac{1}{7^7}+\cdots=\frac{61\pi^7}{184320}.
\end{split}
\end{align}
On the contrary, the even powers provide the Catalan constant $G$, in the first of series
\begin{align}
\begin{split}
&1-\frac{1}{3^2}+\frac{1}{5^2}-\frac{1}{7^2}+\cdots=G=G(1)=0.9159655941\cdots,
\\
&1-\frac{1}{3^4}+\frac{1}{5^4}-\frac{1}{7^4}+\cdots=G(2)=0.9889445517\cdots,
\\
&1-\frac{1}{3^6}+\frac{1}{5^6}-\frac{1}{7^6}+\cdots=G(3)=0.9986852222\cdots,
\end{split}
\label{Catalan}
\end{align}
which are not contained in the above theorem unfortunately. 

\section{Some applications to elliptic functions}

\subsection{Lerch's formula}\quad

Kurokawa, Kurihara, and Saito write, in their book \cite{KKS}, an equality
\begin{align}
\prod_{n=0}^\infty \left(x+n\right)=\frac{\sqrt{2\pi}}{\Gamma(x)},
\label{KKS_1}
\end{align}
which they call Lerch's formula. It should be noted that the left hand side is a {\it divergent infinite product}. 
They {\it prove} this by using their {\it normal product method}, or {\it zeta regularization method}, which will be discussed later 
in \S 4.5 in comparison with Ramanujan's finite part method. 

If we take logarithm of both sides of \eqref{KKS_1}, put the symbol $\text{Pf}$, and set $x=1$, 
we obtain 
\begin{align}
\text{Pf}\left(\sum_{n=0}^\infty \log(1+n)\right)=\log\sqrt{2\pi},
\nonumber
\end{align}  
which is \eqref{zetaprime0}, because $\Gamma(1)=1$. 
Now we wish to understand the equality \eqref{KKS_1} by the finite part method of Ramanujan.
\begin{theorem}
\begin{align}
{\rm Pf}\left(\sum_{n=0}^\infty \log (x+n)\right)=\log\sqrt{2\pi}-\log \Gamma(x).
\label{KKS_2}
\end{align}
\end{theorem}
This is confirmed heuristically by taking $x$ derivatives repeatedly twice, we have
\begin{align}
\begin{split}
&\text{Pf}\left(\sum_{n=0}^\infty \frac{1}{x+n}\right)=-\frac{\Gamma'(x)}{\Gamma(x)}
=\gamma+\sum_{n=0}^\infty \left(\frac{1}{n+x}-\frac{1}{n+1}\right),
\\
&\text{Pf}\left(\sum_{n=0}^\infty \frac{1}{(x+n)^2}\right)=\sum_{n=0}^\infty \frac{1}{(x+n)^2},
\end{split}
\end{align}
where in the first line the expression of di-Gamma function $\psi(x)=\Gamma'(x)/\Gamma(x)$ is used, and 
in the last line the symbol $\text{Pf}$ can be omitted because it is convergent. Therefore our justification goes reversely, 
by integrating twice by introducing the integration constants which can be determined at $x=1$.  

Let us give a proof of \eqref{KKS_2} by the finite part method, by starting from the equality
\begin{align}
\prod_{n=0}^{N}(x+n)=(x)_{N+1}=\frac{\Gamma(x+N+1)}{\Gamma(x)},
\end{align}
where $(x)_{N+1}=x(x+1)\cdots(x+N)$ is the Pochhammer symbol. Taking logarithm of both sides we have
\begin{align}
\sum_{n=0}^{N}\log (x+n)=\log\Gamma(x+N+1)-\log\Gamma(x),
\end{align}
where the first term in the right hand side for large $N$ is given by
\begin{align}
\log\Gamma(x+N+1)=&\left(x+N+\frac{1}{2}\right)\log(x+N)-(x+N)
\label{log_xN}\\
&+\log\sqrt{2\pi}+O\left(\frac{1}{x+N}\right),
\nonumber
\end{align}
which is parallel with \eqref{Nfactorial} replacing $N\rightarrow N+x$. Therefore we obtain finally, 
by taking the finite part under $N\rightarrow\infty$ limit,
\begin{align}
\text{Pf}\left(\sum_{n=0}^\infty \log (x+n)\right)=\log\sqrt{2\pi}-\log\Gamma(x),
\label{secondLerch}
\end{align}
which is \eqref{KKS_2} to be derived.

Let us give another proof of \eqref{KKS_2} which clarifies a relationship of Lerch's formula with the Weierstrass formula. 
We can rewrite \eqref{KKS_2} such that
\begin{align}
\text{Pf}\left[\sum_{n=0}^\infty \log\left(\frac{x+n}{1+n}\right)\right]=-\log \Gamma(x),
\label{newLerch}
\end{align}
because of \eqref{zetaprime0}. Now from the Weierstrass formula
\begin{align}
\frac{1}{\Gamma(x)}=e^{\gamma x}\ x\prod_{m=1}^\infty \left(1+\frac{x}{m}\right) e^{-x/m},
\end{align}
we have, by taking logarithm of both sides, 
\begin{align}
\begin{split}
-\log\Gamma(x)&=\gamma x+\log x+\sum_{m=1}^\infty\left[\log \left(1+\frac{x}{m}\right)-\frac{x}{m}\right],
\\
0&=\gamma+\sum_{m=1}^\infty\left[\log \left(1+\frac{1}{m}\right)-\frac{1}{m}\right],
\end{split}
\end{align}
where the latter is the $x=1$ case of the former.
By subtraction and rearrangement under $\text{Pf}$ symbol, 
which is guaranteed by setting the upper bound $M$ and taking $M\rightarrow \infty$ limit; 
\begin{align}
\sum_{m=1}^\infty =\lim_{M\rightarrow\infty}\sum_{m=1}^M
\nonumber
\end{align}
we have 
\begin{align}
-\log\Gamma(x)&=\text{Pf}\left[(x-1)\left(\gamma-\sum_{m=1}^\infty\frac{1}{m}\right)+
\sum_{n=0}^\infty \log\left(\frac{n+x}{n+1}\right)\right]
\\
&=\text{Pf}\left[\sum_{n=0}^\infty \log\left(\frac{x+n}{1+n}\right)\right],
\nonumber
\end{align}
which is \eqref{newLerch} to be derived, where the equality \eqref{Euler_gamma} is used.

\subsection{Eisenstein sum as Ramanujan's finite part}\quad

The previous theorem \eqref{KKS_2} can be used to interpret the Eisenstein sum as a Ramanujan's finite part. 
Let us take an example of Eisenstein sums used to define a triangular function $\varepsilon_1(x)$, 
which turns out to be $\pi\cot(\pi x)$ as is discussed in Weil's book \cite{Weil_EK},
\begin{align}
\varepsilon_1(x)&=\sum_{\mu\in{\bf Z}} {}_e\ \frac{1}{x+\mu}
=\frac{1}{x}+\lim_{M\rightarrow\infty}\sum_{m=1}^M\left(\frac{1}{m+x}-\frac{1}{m-x}\right)
\label{epsilon1}
\\
&=\frac{1}{x}+\sum_{n=1}^\infty \left(\sum_{m=1}^\infty \frac{2}{m^{2n}}\right)x^{2n-1}\qquad(|x|<1)
\nonumber \\
&=\frac{1}{x}+2 \sum_{n=1}^\infty \zeta(2n)\cdot x^{2n-1},
\nonumber
\end{align}
which is obviously an odd function of $x$.

We wish to show that the second part in the right hand side of \eqref{epsilon1} can be replaced by the Ramanujan's finite part.
\begin{theorem}
\begin{align}
&\lim_{M\rightarrow\infty}\sum_{m=1}^M\left(\frac{1}{m+x}-\frac{1}{m-x}\right)
\label{triangle_Id}
\\
&\qquad\qquad=
{\rm Pf}\left[\sum_{m=1}^\infty\left(\frac{1}{m+x}-\frac{1}{m-x}\right)\right].
\nonumber
\end{align}
\end{theorem}
\noindent
The symbol ${\rm Pf}$ can be omitted since both sides are convergent because the summands are of the order $O(m^{-2})$ which is convergent.

The proof goes as follows. We have, in the same way as \eqref{log_xN},
\begin{align};
\sum_{n=1}^N\log(n+a)=&\int_0^N\log(x+a)dx+\frac{1}{2}\log(N+a)
\\
&+C(a)+\frac{1/6}{2}\frac{1}{N+a}+O\left(\frac{1}{(N+a)^3}\right),
\nonumber
\end{align}
where the constant part $C(a)$ is given by
\begin{align}
C(a)=\log\sqrt{2\pi}-\log\Gamma(a+1),
\end{align}
which implies, in accordance with \eqref{secondLerch},
\begin{align}
\text{Pf}\left(\sum_{n=1}^\infty \log(n+a)\right)=C(a)=\log\sqrt{2\pi}-\log\Gamma(a+1).
\end{align}
Therefore by writing
\begin{align}
D(a)&=C'(a)=-\frac{\Gamma'(a+1)}{\Gamma(a+1)}
=\gamma+\text{Pf}\left[\sum_{m=1}^\infty\left(\frac{1}{m+a}-\frac{1}{m}\right)\right],
\end{align}
we obtain
\begin{align}
\varepsilon_1(x)&=\frac{1}{x}+D(x)-D(-x)
\\
&=\frac{1}{x}+{\rm Pf}\left[\sum_{m=1}^\infty \left(\frac{1}{m+x}-\frac{1}{m-x}\right)\right],
\nonumber
\end{align}
\noindent
which is to be derived. As was remarked, the symbol \text{Pf} can be omitted in the final expression, 
although it is necessary in the course of derivations.

According to the theory of complex functions, $\varepsilon_1(x)$ has simple poles at every $x \in \mathbf{Z}$ with the common residue 
($=1$), implying $\varepsilon_1(x)=\pi\cot(\pi x)$. Hence we can obtain 
\begin{align}
\begin{split}
&\log\sin(\pi x)=\log(\pi x)+\sum_{m=1}^\infty \log\left(1-\frac{x^2}{m^2}\right)
\\
&\Longleftrightarrow\quad
\frac{\sin(\pi x)}{\pi x}=\prod_{m=1}^\infty \left(1-\frac{x^2}{m^2}\right)
\end{split}
\end{align}
by $x$ integration with a suitable integration constant. This is Euler's formula used in the famous Basel problem. 

\subsection{Double series for elliptic functions}\quad

In a similar way, let us show the elliptic functions defined by Eisenstein sum can also be replaced by Ramanujan's finite part. 

We introduce the $\Psi$ function below, which is an extension of those discussed by Serre \cite{Serre}, Weil \cite{Weil_EK}, 
and Candelpergher \cite{Candelpergher}, 
with additional parameter $x$, 
\begin{align}
\Psi(x; z_1, z_2)=\sum_{\mu, \nu \in {\bf Z}} \frac{1}{(x+\mu+\nu z_1)(x+\mu+\nu z_2)},
\end{align}
which becomes Weil's $E_2(x)=-dE_1(x)/dx$ if $z_1=z_2=z$ by replacing his $(u,\ v)=(1,\ z)$ ($\text{Im}\ z>0$).  
And it becomes Serre's and Candelpergher's one if we set $x\rightarrow 0$ further. 
Such limit is obtained by considering first
\begin{align}
\Psi(0; z_1,z_2)&=\lim_{x\rightarrow 0}\left(\Psi(x; z_1, z_2)-\frac{1}{x^2}\right)
\label{x_0}
\\
&=\sum_{\mu,\nu}{}'\frac{1}{(\mu+\nu z_1)(\mu+\nu z_2)},
\nonumber
\end{align}
then by setting $z_1=z_2=z$. The prime of $\sum{}'$ implies to omit $\mu=\nu=0$ in the summation. 

It should be noted that $\Psi(x+1;z_1,z_2)=\Psi(x;z_1,z_2)$, {\it i.e.} a periodic function, 
which can be verified by rewriting $x\rightarrow x+1,\ \mu+1\rightarrow \mu$. 
Hence we can restrict $0<x<1$ here and hereafter. 

One of important points in the following discussions is whether each $z_1,\ z_2$ belongs to the upper or lower half complex plane. 
Especially to be able to set $z_1=z_2=z$ they must be in the {\it same} region. 
On the contrary to apply $\Psi$ to the Kronecker's first limit formula, $z_1$ and $z_2$ belong to 
the {\it different} regions. 
In fact we have to set $z_2=\overline{z_1}$ (complex conjugate) for the positive definite quadratic form. 
Another important point is that the double sums like $\Psi$ potentially contain a logarithmic divergent term, 
which has the same origin with the term $\lim_{s\rightarrow 1} \frac{1}{s-1}$ in $\zeta(s)$, as will be shown below. 

To discuss these points, firstly let us divide $\Psi$ into two parts of $\nu=0$ and $\nu\neq 0$, 
\begin{align}
&\Psi=\Psi_1+\Psi_2,
\\
\begin{split}
&\quad\Psi_1(x)=\sum_\mu \frac{1}{(x+\mu)^2},
\\
&\quad\Psi_2(x)=\sum_{\nu\neq 0}\sum_\mu \frac{1}{\nu(z_1-z_2)}\left(\frac{1}{x+\mu+\nu z_2}-\frac{1}{x+\mu+\nu z_1}\right),
\end{split}
\nonumber
\end{align}
where the first part $\Psi_1$ is convergent if $x$ is not an integer (such as $0<x<1$). To consider the case $x=0$, 
we use the procedure of \eqref{x_0}, which gives $\Psi_1(0)=2\cdot\zeta(2)=\pi^2/3$. 

It should be noted also that $\Psi_1$ is related with Hurwitz zeta function $\zeta(s, x)$ defined by
\begin{align}
\zeta(s, x)=\sum_{n=0}^\infty \frac{1}{(n+x)^s},\qquad (s>1,\ x>0)
\end{align}
of the second degree $s=2$. In fact we have
\begin{align}
\Psi_1(x)=\zeta(2, x)+\zeta(2,1-x).\qquad (0<x<1)
\label{Hurwitz}
\end{align} 
By the way, this relation is $s=2$ case of 
\begin{align}
\sum_{\mu\in{\bf Z}}\frac{1}{(\mu+x)^s}=\zeta(s, x)+(-1)^s\cdot\zeta(s, 1-x),
\end{align}
which also holds for $0<x<1,\ s>1$. It should be noted however that the left hand side can be continued outside of $0<x<1$ periodically, 
which is verified by changing $x\rightarrow x+1$ and $\mu+1\rightarrow\mu$. 

The second part $\Psi_2$ becomes after $\mu$ summation,
\begin{align}
\Psi_2(x)=\sum_{\nu\neq 0}\frac{\pi}{\nu(z_1-z_2)}\left( \cot[\pi(x+\nu z_2)]-\cot[(x+\nu z_1)]\right),
\end{align}
by using the result of the previous subsection
\begin{align}
\sum_\mu \frac{1}{\mu+x+\nu z}=\varepsilon_1(x+\nu z)=\pi\cot[\pi(x+ \nu z)].
\nonumber
\end{align}

Here the asymptotic behavior of $\cot[\pi(x+\nu z)]$ for $\nu\rightarrow\pm\infty$ depends on $\text{Im}\ z>0$ or $\text{Im}\ z<0$. 
Rewriting $\nu=\pm n$ in summation, we have
\begin{align}
&\sum_{\nu\neq 0}\frac{\pi}{\nu}\cot[\pi(x+\nu z)]
\\
&\qquad=\sum_{n=1}^\infty \frac{\pi}{n}\left(\cot[\pi(nz+x)]+\cot[\pi(nz-x)]\right)
\nonumber
\end{align}
which becomes when $\text{Im}\ z>0$ 
\begin{align}
&=\sum_{n=1}^\infty\frac{2\pi i}{n}\cdot\left(1-\frac{1}{1-e^{2\pi i(nz+x)}}-\frac{1}{1-e^{2\pi i(nz-x)}}\right),
\\
&=\sum_{n=1}^\infty\frac{2\pi i}{n}\left[-1-\sum_{m=1}^\infty \left(e^{2\pi im(nz+x)}+e^{2\pi im(nz-x)}\right)\right]
\nonumber \\
&=-\sum_{n=1}^\infty \frac{2\pi i}{n}+4\pi i\sum_{m=1}^\infty \cos(2\pi mx)\log\left(1-e^{2\pi i mz}\right),
\nonumber
\end{align}
by noting $|e^{2\pi i mz}|<1$. On the contrary when $\text{Im}\ z<0$ it becomes 
\begin{align}
&=\sum_{n=1}^\infty\frac{2\pi i}{n}\left(\frac{1}{1-e^{-2\pi i(nz+x)}}+\frac{1}{1-e^{-2\pi i(nz-x)}}-1\right)
\\
&=\sum_{n=1}^\infty\frac{2\pi i}{n}\left[+1+\sum_{m=1}^\infty \left(e^{-2\pi im(nz+x)}+e^{-2\pi im(nz-x)}\right)\right]
\nonumber \\
&=+\sum_{n=1}^\infty \frac{2\pi i}{n}-4\pi i\sum_{m=1}^\infty \cos(2\pi mx)\log\left(1-e^{-2\pi i mz}\right),
\nonumber\end{align}
by noting $|e^{-2\pi i mz}|<1$. 
Here the infinite term $\sum_{n=1}^\infty \frac{1}{n}$ cancels out only when $z_1$ and $z_2$ belong to the same region. 
When $z_1,\ z_2$ belong to different regions, this divergent term can be replaced by the Euler constant $\gamma$, by using the 
finite part method 
\begin{align}
\text{Pf}\left(\sum_{n=1}^\infty \frac{1}{n}\right)=\gamma,
\nonumber
\end{align}
which is \eqref{Euler_gamma}. 
Let us state the above results as the theorem. 

\begin{theorem}
Using Ramanujan's finite part, we have
\begin{align}
\Psi(x; z_1, z_2)&={\rm Pf}\left(\sum_{\mu, \nu}\frac{1}{(x+\mu+\nu z_1)(x+\mu+\nu z_2)}\right)
\\
&=\Psi_1(x)+\Psi_2(x; z_1,z_2),
\nonumber
\end{align}
where $\Psi_1,\ \Psi_2$ are given by
\begin{align}
\Psi_1(x)=\sum_\mu{}' \frac{1}{(x+\mu)^2}
\label{lemma0}
\end{align}
and
\begin{align}
\Psi_2(x; z_1,z_2)=\frac{4\pi i}{z_1-z_2}\sum_{m=1}^\infty \cos(2\pi m x)\log\left(\frac{1-e^{2\pi i mz_2}}{1-e^{2\pi imz_1}}\right),
\label{th1}
\end{align}
when ${\rm Im}\ z_1>0,\ {\rm Im}\ z_2>0$. On the other hand, when ${\rm Im}\ z_1>0,\ {\rm Im}\ z_2<0$, we have
\begin{align}
&\Psi_2(x; z_1,z_2)=\frac{4\pi i}{z_1-z_2}\cdot \gamma
\label{th2}\\
&\quad-\frac{4\pi i}{z_1-z_2}\sum_{m=1}^\infty \cos(2\pi m x)\log\left[(1-e^{2\pi i mz_1})(1-e^{-2\pi imz_2})\right].
\nonumber
\end{align}
Other remaining two cases are analogous, since $z_1,\ z_2$ are exchangeable in the definition of $\Psi$. 
\end{theorem}
\noindent
The prime of $\sum_\mu{}'$ in \eqref{lemma0} implies to omit $\mu=-x$ in summation if $x$ is an integer. 
Some cases of $\Psi_1(x)$ for special values of $x$ are computed in the next subsection, together with a general formula. \\

From this theorem we obtain rapidly the following lemmas for $\Psi_2$, while $\Psi_1$ is the same commonly.
\begin{lemma}
Taking the limit of $z_1=z_2=z$ with ${\rm Im}\ z>0$, we have 
\begin{align}
\Psi_2(x;z,z)&={\rm Pf}\left(\sum_{\nu\neq 0}\sum_\mu\frac{1}{(x+\mu+\nu z)^2}\right)
\label{lemma1}\\
&=-8\pi^2\sum_{m=1}^\infty \cos(2\pi mx)\cdot\frac{m\ e^{2\pi i mz}}{1-e^{2\pi i mz}},
\nonumber
\end{align}
which is convergent.
\end{lemma}
Let us give some examples. 

\noindent
{\bf (Example 4.1)}\quad For the case of $x=0$ and $z_1=z_2=i$, we have
\begin{align}
\Psi_2(0; i, i)&={\rm Pf}\left(\sum_{\nu\neq 0}\sum_\mu\frac{1}{(\mu+\nu i)^2}\right)
\\
&=-8\pi^2\sum_{m=1}^\infty\frac{m\cdot e^{-2\pi m}}{1-e^{-2\pi m}}
\nonumber \\
&
=-0.1482754801\cdots,
\nonumber
\end{align}
while $\Psi_1(0)=\pi^2/3=3.2898681336\cdots$. Here the sum in the right hand side is written as
\begin{align}
\sum_{m=1}^\infty
\frac{m}{e^{2\pi m}-1}=\frac{1}{24}-\frac{1}{8\pi}=0.0018779308\cdots,
\end{align}
which is one of the Lambert series. Hence Lemma 4.4 can be considered as the generating function of such Lambert series. 
It should be noted that here non-commutability of summation order is concerned,
\begin{align}
\sum_{n=1}^\infty\sum_{m=1}^\infty \frac{m^2-n^2}{(m^2+n^2)^2}=+\frac{\pi}{4},\quad
\sum_{m=1}^\infty\sum_{n=1}^\infty \frac{m^2-n^2}{(m^2+n^2)^2}=-\frac{\pi}{4}.
\end{align}
Such non-commutability is discussed in general settings by Serre \cite{Serre}, and Candelpergher \cite{Candelpergher}. 

\noindent
{\bf (Example 4.2)}\quad For the case of $x=\frac{1}{2}$ and $z_1=z_2=i$, we have
\begin{align}
\Psi_2\left(\frac{1}{2}; i, i\right)&={\rm Pf}\left(\sum_{\nu\neq 0}\sum_\mu\frac{1}{(\mu+\frac{1}{2}+\nu i)^2}\right)
\\
&=-8\pi^2\sum_{m=1}^\infty(-1)^m\frac{m\cdot e^{-2\pi m}}{1-e^{-2\pi m}}
\nonumber
\\
&= 0.1471740705\cdots,
\nonumber
\end{align}
while the value of $\Psi_1(\frac{1}{2})=\pi^2=9.8696044010\cdots$.\\

When $z_1\neq z_2$ especially $z_1=z,\ z_2=\overline{z}$ case, we have the next lemma.

\begin{lemma}
Taking $z_1=z,\ z_2=\bar{z}$ with ${\rm Im}\ z>0$, we have 
\begin{align}
&\Psi_2(x; z, \bar{z})={\rm Pf}\left(\sum_{\nu\neq 0}\sum_{\mu} \frac{1}{(x+\mu+\nu z)(x+\mu+\nu\bar{z})}\right)
\label{lemma2}
\\
&\qquad\quad=\frac{2\pi}{{\rm Im}\ z}\left(\gamma-\sum_{m=1}^\infty 
\cos(2\pi mx)\cdot\log\left|\left(1-e^{2\pi imz}\right)\right|^2\right),
\nonumber
\end{align}
which is an extension, with additional parameter $x$, of the Kronecker's first limit formula.
\end{lemma}

The parameter $x$ gives remarkable effect by setting non-zero $x$ values such as $x=\frac{1}{2},\ \frac{1}{3},$ etc.,  
due to the coefficient $\cos(2\pi m x)$, which makes us to leave from the simple expression by Dedekind $\eta$ function. 
Let us give some examples. 

\noindent
{\bf (Example 4.3)}\quad For the case of $x=\frac{1}{2}$ and $z_1=i,\ z_2=-i$, we have
\begin{align}
&\Psi_2\left(\frac{1}{2}; i, -i\right)=\text{Pf}\left(\sum_{\nu\neq 0}\sum_{\mu}\frac{1}{(\mu+\frac{1}{2})^2+\nu^2}\right)
\\
&\quad=2\pi\gamma+4\pi\sum_{m=1}^\infty \log\left[ \frac{1-e^{-2\pi\cdot(2m-1)}}{1-e^{-2\pi\cdot 2m}}\right]
\nonumber
\\
&\quad=3.6033078100\cdots,
\nonumber
\end{align}
while the value of $\Psi_1(\frac{1}{2})=\pi^2=9.8696044010\cdots$. 

The sum of logarithm part can be rewritten as 
\begin{align}
S=\sum_{m=1}^\infty \log\left[ \frac{1-e^{-2\pi\cdot(2m-1)}}{1-e^{-2\pi\cdot 2m}}\right]
=\sum_{m=1}^\infty \log \left[\frac{(1-e^{-2\pi m})}{(1-e^{-4\pi m})^2}\right],
\end{align}
which can be expressed, in terms of the $\eta$ function ($q=e^{2\pi i\tau}$) 
\begin{align}
&\eta(\tau)=q^{1/24}\prod_{m=1}^\infty (1-q^m)
\\
&\Longleftrightarrow\quad
\sum_{m=1}^\infty \log(1-q^m)=\log \eta(\tau)-\frac{\pi i\tau}{12},
\nonumber
\end{align}
such as
\begin{align}
S&=\left(\log \eta(i)-\frac{-\pi}{12}\right)-2\cdot\left(\log \eta(2i)-\frac{-2\pi}{12}\right)
\\
&=\log \eta(i)-2 \log\eta(2i)-\frac{\pi}{4}.
\nonumber
\end{align}
Therefore the logarithm part is written not by single $\eta(\tau)$ but by linear combination of $\eta(\tau)$ and $\eta(2\tau)$ 
with a constant term for the case of $x=\frac{1}{2}$.

\noindent
{\bf (Example 4.4)}\quad For the case of $x=\frac{1}{3}$ with the same $z_1, z_2$, we have
\begin{align}
&\Psi_2\left(\frac{1}{3}; i, -i\right)=\text{Pf}\left(\sum_{\nu\neq 0}\sum_{\mu}\frac{1}{(\mu+\frac{1}{3})^2+\nu^2}\right)
\\
&\quad=2\pi\gamma+2\pi\sum_{m=1}^\infty \log\left[ \frac{(1-e^{-2\pi\cdot (3m-1)})(1-e^{-2\pi\cdot(3m-2)})}{(1-e^{-2\pi\cdot 3m})^2} \right]
\nonumber
\\
&\quad=  3.6149866966\cdots,
\nonumber
\end{align}
while the value of $\Psi_1(\frac{1}{3})=\frac{4}{3}\pi^2=13.1594725347\cdots$. 

The logarithm part is expressed by
\begin{align}
&\sum_{m=1}^\infty \log\left[ \frac{(1-e^{-2\pi\cdot (3m-1)})(1-e^{-2\pi\cdot(3m-2)})}{(1-e^{-2\pi\cdot 3m})^2} \right]
\\
&\qquad=\eta(i)-3 \eta(3i)-\frac{2\pi}{3}
\nonumber
\end{align}
similar to the previous example.\\

According to Siegel \cite{Siegel} (eq.(35) in \S1), the following equality, {\it i.e.} Kronecker's second limit formula, 
holds.

\begin{theorem}\quad Using our notations, for $0<\xi, \eta<1$ 
\begin{align}
&\sum_{\mu, \nu \in{\bf Z}}{}'\frac{e^{2\pi i(\mu\xi+\nu\eta)}}{(\mu+\nu z_1)(\mu+\nu z_2)}
=2\pi^2\left(\xi^2-\xi+\frac{1}{6}\right)
\label{Siegel}
\\
&\qquad\qquad-\frac{2\pi i}{z_1-z_2}\left(\log \Xi_0+\sum_{m=1}^\infty \log\Xi_m\right),
\nonumber
\end{align}
where the prime in $\sum{}'$ implies to omit $\mu=\nu=0$ as usual. Here $\Xi_0$ and $\Xi_m$ are given by 
\begin{align}
&\Xi_0=(1-e^{-2\pi iw_1})(1-e^{2\pi i w_2}),
\\
&\Xi_m=(1-e^{2\pi i(mz_1-w_1)})(1-e^{-2\pi i(mz_2-w_2)})
\\
&\quad\quad\times(1-e^{2\pi i(mz_1+w_1)})(1-e^{-2\pi i(mz_2+w_2)}),
\nonumber
\end{align}
and $w_1,\ w_2$ are given by
\begin{align}
w_1=\eta-\xi z_1,\qquad
w_2=\eta-\xi z_2,
\end{align}
where ${\rm Im}\ z_1>0,\ {\rm Im}\ z_2<0$ are assumed.
\end{theorem}

Now let us show that the limit $\xi=\eta\rightarrow 0$ of \eqref{Siegel}, 
which corresponds to $w_1, w_2 \rightarrow 0$, is nothing but our $\Psi$ of $x=0$ case. 
Firstly it is easy to recognize
\begin{align}
\lim_{\xi\rightarrow 0} 2\pi^2\left(\xi^2-\xi+\frac{1}{6}\right)=\frac{\pi^2}{3}=\sum_{\mu\in{\bf Z}}{}'\frac{1}{\mu^2}=\Psi_1(0),
\end{align}
and secondly because 
\begin{align}
\log \Xi_0=-\sum_{n=1}^\infty \frac{1}{n}\left[ (e^{-2\pi iw_1})^n+(e^{2\pi iw_2})^n \right],
\nonumber
\end{align}
we have 
\begin{align}
\lim_{w_1,w_2\rightarrow 0}\left(-\frac{2\pi i}{z_1-z_2}\ \log \Xi_0 \right)=
\frac{4\pi i}{z_1-z_2}\sum_{n=1}^\infty \frac{1}{n},
\end{align}
which is the first term of $\Psi_2(0;z_1,z_2)$ in \eqref{th2} under the $\text{Pf}$ symbol. 
Finally we find
\begin{align}
&\lim_{w_1,w_2\rightarrow 0}\left(-\frac{2\pi i}{z_1-z_2}\sum_{m=1}^\infty \log\Xi_m\right)
\\
&\qquad\quad =-\frac{4\pi i}{z_1-z_2}\sum_{m=1}^\infty \log\left[(1-e^{2\pi imz_1})(1-e^{-2\pi i mz_2})\right],
\nonumber
\end{align}
which is nothing but the second term of \eqref{th2} with $x=0$. 

Thus we have confirmed that $\Psi(0; z_1,z_2)$ corresponds to the limit $\xi,\eta\rightarrow 0$ of the Kronecker's second limit formula, 
having the same left hand side.  
In the next subsection we will consider such extension of the second limit formula having extra parameter $x$.

\subsection{Extension of Kronecker's second limit formula}\quad

In this subsection we wish to consider
\begin{align}
&\Phi(\xi,\eta; x; z_1, z_2)=\text{Pf}\left(\sum_{\mu, \nu \in {\bf Z}} \frac{e^{-2\pi i(\mu\xi+\nu\eta)}}{(x+\mu+\nu z_1)(x+\mu+\nu z_2)}\right),
\end{align}
which is the extension of the previous $\Psi(x; z_1, z_2)$ having parameters $\xi$ and $\eta$, that is, an extension of 
the Kronecker's second limit formula having parameter $x$.  
We divide this into a sum of two parts $\nu=0$ and $\nu\neq 0$ as before,
\begin{align}
&\Phi=\Phi_1+\Phi_2,
\\
&\Phi_1(\xi; x)=\text{Pf}\left(\sum_\mu \frac{e^{-2\pi i \mu\xi}}{(x+\mu)^2}\right)=\sum_\mu{}'\frac{e^{-2\pi i \mu\xi}}{(x+\mu)^2},
\nonumber
\\
&\Phi_2(\xi,\eta; x; z_1, z_2)=
\text{Pf}\left(\sum_{\nu\neq 0}\sum_\mu \frac{e^{-2\pi i(\mu\xi+\nu\eta)}}{(x+\mu+\nu z_1)(x+\mu+\nu z_2)}\right).
\nonumber
\end{align}

Let us discuss first on $\Phi_1(\xi; x)$, which is periodic for $\xi$, and quasi-periodic for $x$, such that
\begin{align}
\Phi_1(\xi+1; x)=\Phi_1(\xi; x),\quad
\Phi_1(\xi; x+1)=e^{2\pi i \xi}\cdot\Phi_1(\xi; x),
\end{align}
the latter of which holds if $x$ is not an integer. By the way, $\Phi_2$ also has the same properties about periodicity. 
Let us consider mainly the case $0< \xi<1,\ 0< x<1$ below.

Now $\Phi_1$ can be computed in two ways. The first one is analogous to Weil's method \cite{Weil_EK},
\begin{align}
\Phi_1(\xi; x)=-\frac{\partial}{\partial x}\left(\sum_\mu{}'\ \frac{e^{-2\pi i\mu\xi}}{x+\mu}\right),
\end{align}
where the sum in parenthesis is given by \eqref{Bel}, in our notations
\begin{align}
\sum_\mu \frac{e^{-2\pi i\mu\xi}}{x+\mu}=2\pi i\cdot\frac{e^{2\pi i x\xi}}{e^{2\pi i x}-1},\qquad (0<x<1,\ 0<\xi<1)
\end{align}
because $\sum_\mu{}'=\sum_\mu$ when $x$ is not integer. 
It should be noted however that the right hand side does not have a periodic form in $\xi$. 
In fact, it is a discontinuous function of $\xi$, whose value at discontinuity is given by {\it Dirichlet's prescription} 
in the theory of Fourier series expansion, which is stated as follows. 
If a periodic function $f(\xi),\ (0<\xi<1)$, which is discontinuous at $\xi=0,\ 1$, the value at $\xi=0$ and $\xi=1$ is given by
$(f(0)+f(1))/2$. Thus we have 
\begin{align}
\sum_\mu\frac{e^{-2\pi i\mu\xi}}{x+\mu}=
\begin{cases}
2\pi i\cdot\frac{e^{2\pi ix\xi}}{e^{2\pi ix}-1},\quad &(0<\xi<1)
\\
\\
\pi i\cdot\frac{e^{2\pi ix}+1}{e^{2\pi ix}-1},\quad &(\xi=0,\ 1)
\end{cases}
\label{E0}
\end{align}
the latter of which is nothing but $\pi\cot(\pi x)$ already appeared. 

Thus $\Phi_1$ is obtained by taking $x$ derivative of \eqref{E0}. 
\begin{theorem}\quad For $0<x<1$ we have
\begin{align}
\Phi_1(\xi; x)=
\begin{cases}
\frac{4\pi^2\cdot e^{2\pi ix\xi}}{(e^{2\pi ix}-1)^2}\cdot\left[ (e^{2\pi ix}-1)\xi -e^{2\pi ix} \right],\quad &(0<\xi<1)
\\
\\
\frac{\pi^2}{\sin^2(\pi x)}.\quad &(\xi=0,\ 1)
\end{cases}
\label{Phi1}
\end{align}
\end{theorem}
\noindent
The latter formula is also computed by Dirichlet's prescription of the former. 

Although the above formula diverges at $x=0$, for such case we have by using \eqref{Bel_2pi},
\begin{align}
\Phi_1(\xi; 0)&=\lim_{x\rightarrow 0}
\left[-\frac{\partial}{\partial x}\left(\frac{1}{x}+(2\pi i)b_1(\xi)+(2\pi i)^2b_2(\xi)\frac{x}{2}
+\cdots\right)\right]
\label{Phi0}
\\
&=2\pi^2b_2(\xi)=2\pi^2\left(\xi^2-\xi+\frac{1}{6}\right),
\nonumber
\end{align}
where the term $\frac{1}{x}$ can be omitted under $\sum_\mu{}'$ or $\text{Pf}$ symbol.  

Let us extract some concrete examples from this theorem. 

\noindent
{\bf (Example 4.5)}\quad For $\xi=0$ and $x=\frac{1}{2},\ \frac{1}{3}$, we have
\begin{align}
\begin{split}
&\sum_{\mu\in{\bf Z}}\frac{1}{(\mu+\frac{1}{2})^2}=2\times 2^2\left(1-\frac{1}{2^2}\right)\zeta(2)=\pi^2,
\\
&\sum_{\mu\in{\bf Z}}\frac{1}{(\mu+\frac{1}{3})^2}=3^2\left(1-\frac{1}{3^2}\right)\zeta(2)=\frac{4}{3}\ \pi^2,
\end{split}
\end{align}
which are consistent with the latter formula of \eqref{Phi1}.

On the other hand, for $\xi=\frac{1}{2}$ and $x=0$, we have
\begin{align}
\Phi_1\left(\frac{1}{2}; 0 \right)=\sum_{\mu\in{\bf Z}}{}'\frac{(-1)^\mu}{\mu^2}=-\frac{\pi^2}{6},
\label{Phi_0}
\end{align}
by using \eqref{Phi0}. And for $\xi=\frac{1}{2},\ x\neq 0$, since
\begin{align}
\Phi_1\left(\frac{1}{2};x\right)=\pi^2\cdot\frac{\cos(\pi x)}{\sin^2(\pi x)},
\label{Phi1formula}
\end{align}
we have for $x=\frac{1}{2},\ \frac{1}{3}$,
\begin{align}
\begin{split}
&\sum_{\mu\in{\bf Z}}\frac{(-1)^\mu}{(\mu+\frac{1}{2})^2}=
\sum_{m=0}^\infty\frac{(-1)^m}{(m+\frac{1}{2})^2}+\sum_{m=1}^\infty\frac{(-1)^m}{(m-\frac{1}{2})^2}=0,,
\\
&\sum_{\mu\in{\bf Z}}\frac{(-1)^\mu}{(\mu+\frac{1}{3})^2}=
3^2\left(1-\frac{1}{3^2}\right)\zeta_F(2)=\frac{2}{3}\ \pi^2,
\end{split}
\end{align}
which are consistent with \eqref{Phi1formula}.

Another way of computing $\Phi_1$ is to rewrite
\begin{align}
\Phi_1(\xi; x)=e^{2\pi ix\xi}\sum_\mu{}' \frac{e^{-2\pi i(x+\mu)\xi}}{(x+\mu)^2}.
\end{align}
where the function 
\begin{align}
\phi_1(\xi; x)=\sum_\mu{}' \frac{e^{-2\pi i(x+\mu)\xi}}{(x+\mu)^2},
\end{align}
is periodic with respect to non-integer $x$ variable, $\phi_1(\xi; x+1)=\phi_1(\xi; x)$, and satisfies the differential equation
\begin{align}
\frac{1}{(-2\pi i)^2 }\ \frac{\partial^2 \phi_1}{\partial \xi^2}&=\sum_\mu e^{-2\pi i(x+\mu)\xi}
\\
&=e^{-2\pi ix\xi}\cdot\sum_\mu e^{-2\pi i\mu\xi}=e^{-2\pi i x\xi}\cdot\sum_{m\in{\bf Z}}\delta(\xi-m),
\nonumber
\end{align}
where $\delta(\xi)$ is Dirac's delta function. 
Therefore the right hand side vanishes for $0<\xi<1$, which implies $\phi_1(\xi)$ is a linear function 
being discontinuous at $\xi=0$ and $\xi=1$,
\begin{align}
\phi_1(\xi; x)=b(x)\cdot\xi+c(x),\qquad (0<\xi<1).
\end{align}
By comparing this with \eqref{Phi1}, we can find explicit forms of $b(x)$ and $c(x)$ as follows,
\begin{align}
b(x)=\frac{4\pi^2}{e^{2\pi ix}-1}, \qquad
c(x)=-\frac{4\pi^2\cdot e^{2\pi ix}}{(e^{2\pi ix}-1)^2}.
\end{align}
\\

Let us consider now to compute $\Phi_2$, defined by
\begin{align}
&\Phi_2(\xi,\eta; x; z_1, z_2)=
\text{Pf}\left(\sum_{\nu\neq 0}\sum_\mu \frac{e^{-2\pi i(\mu\xi+\nu\eta)}}{(x+\mu+\nu z_1)(x+\mu+\nu z_2)}\right),
\nonumber
\end{align}
where by using the equality
\begin{align}
\frac{e^{-2\pi i(\mu\xi+\nu\eta)}}{(x+\mu+\nu z_1)(x+\mu+\nu z_2)}
=\frac{e^{-2\pi i\nu\eta}}{(z_1-z_2)\nu}\left(\frac{e^{-2\pi i\mu\xi}}{x+\mu+\nu z_2}-\frac{e^{-2\pi i\mu\xi}}{x+\mu+\nu z_1}\right)
\nonumber
\end{align}
as before, and by writing here $\nu=\pm n$ we have for each $z=z_1,\ z_2$,
\begin{align}
&\sum_{n=1}^\infty\left(\frac{e^{-2\pi in\eta}}{n}\sum_\mu \frac{e^{-2\pi i \mu\xi}}{x+\mu+nz}-
\frac{e^{2\pi i n\eta}}{n}\sum_\mu\frac{e^{-2\pi i\mu\xi}}{x+\mu-nz}\right)
\\
&=\sum_{n=1}^\infty \frac{2\pi i}{n}\cdot \frac{e^{2\pi i x\xi}\cdot e^{-2\pi in(\eta-z\xi)}}{e^{2\pi i(x+nz)}-1}
-\sum_{n=1}^\infty \frac{2\pi i}{n}\cdot \frac{e^{2\pi i x\xi}\cdot e^{2\pi in(\eta-z\xi)}}{e^{2\pi i(x-nz)}-1},
\nonumber
\end{align}
by using \eqref{Bel}. Here we can introduce as before $w_1=\eta-z_1\xi,\ w_2=\eta-z_2\xi$ by setting $z=z_1,\ z_2$. 

We can expand for $n>0$ the two denominators such that
\begin{align}
\frac{1}{e^{2\pi i(x+nz)}-1}=
\begin{cases}
-\sum_{m=0}^\infty e^{+2\pi i m(x+nz)},\quad &(\text{Im}\ z>0)
\\
\\
+\sum_{m=1}^\infty e^{-2\pi i m(x+nz)},\quad &(\text{Im}\ z<0)
\end{cases}
\end{align}
and 
\begin{align}
\frac{1}{e^{2\pi i(x-nz)}-1}=
\begin{cases}
+\sum_{m=1}^\infty e^{-2\pi i m(x-nz)},\quad &(\text{Im}\ z>0)
\\
\\
-\sum_{m=0}^\infty e^{+2\pi i m(x-nz)},\quad &(\text{Im}\ z<0)
\end{cases}
\end{align}
which are nothing but the Euler's expansion
\begin{align}
\frac{1}{u-1}=
\begin{cases}
-\sum_{m=0}^\infty u^m,\quad &(|u|<1)
\\
\\
+\sum_{m=1}^\infty u^{-m},\quad &(|u|>1).
\end{cases}
\end{align}
In this way we can obtain the final result by taking summations $n$ first and $m$ next, that is the following theorem.
\begin{theorem}\quad Assuming $\text{Im}\ z_1>0,\ \text{Im}\ z_2<0$, we have
\begin{align}
&\Phi_2(\xi,\eta;x;z_1,z_2)=-\frac{2\pi i\cdot e^{2\pi i x\xi}}{z_1-z_2}
\\
&\quad\times\left[\log \Xi_0+\sum_{m=1}^\infty \left\{e^{+2\pi imx}\log \Xi_m^{(+)}
+e^{-2\pi imx} \log \Xi_m^{(-)} \right\}\right]
\nonumber
\end{align}
where
\begin{align}
\begin{split}
&\Xi_0=(1-e^{-2\pi iw_1})(1-e^{2\pi iw_2}),
\\
&\Xi_m^{(+)}=(1-e^{2\pi i(mz_1-w_1)})(1-e^{-2\pi i(mz_2-w_2)})
\\
&\Xi_m^{(-)}=(1-e^{2\pi i(mz_1+w_1)})(1-e^{-2\pi i(mz_2+w_2)})
\end{split}
\end{align}
and we set $w_1=\eta-z_1\xi,\ w_2=\eta-z_2\xi$ as before.
\end{theorem}
\noindent
This is our extension of the Kronecker's second limit formula.

The prefactor $e^{2\pi ix\xi}$ in $\Phi_2$ is common with $\Phi_1$ in \eqref{Phi1}, 
and is related with quasi-periodicity for $x$, $\Phi(x+1)=e^{2\pi i\xi}\ \Phi(x)$. \\

\noindent
{\bf (Example 4.6)}\quad
Let us consider the case of $\xi=\eta=\frac{1}{2}$, and $z_1=i,\ z_2=-i$, which is an interesting case by itself. \\
By writing $\Phi_2(\frac{1}{2}, \frac{1}{2}; x; i, -i)=\Phi_2(x)$ in short, we obtain
\begin{align}
\Phi_2(x)&=\text{Pf}\left(\sum_{\nu\neq 0,\ \mu}\ \frac{(-1)^{\mu+\nu}}{(x+\mu)^2+\nu^2}\right)
\label{Phi2}
\\
&=-4\pi\left(\sum_{m=1}^\infty \cos[\pi x(2m-1)]\log\left(1+e^{-\pi(2m-1)}\right)\right),
\nonumber
\end{align}
by applying {\bf Theorem 4.8}, because
\begin{align}
\begin{split}
&\Xi_0=(1+e^{-\pi})^2,
\\
&\Xi_m^{(+)}=(1+e^{-\pi(2m+1)})^2,
\\
&\Xi_m^{(-)}=(1+e^{-\pi(2m-1)})^2,
\end{split}
\end{align}
by using $w_1=(1-i)/2,\ w_2=(1+i)/2$.

Let us compute explicitly for $x=0,\ \frac{1}{2},\ \frac{1}{3}$ cases. \\
For $x=0$ we have
\begin{align}
\Phi_2(0)&=-4\pi\sum_{m=1}^\infty \log\left(1+e^{-\pi(2m-1)}\right)
\\
&=-4\pi \log \left[q_2(i)\right]=-0.5326520234\cdots,
\nonumber
\end{align}
which gives $q_2(i)=1.0432982626\cdots$, numerically. 

This $q_2(i)$ is one of the four infinite products introduced by Jacobi, 
\begin{align}
q_2(\tau)=\prod_{m=1}^\infty\left(1+q^{2m-1}\right),\qquad (q=e^{\pi i\tau})
\end{align}
for $\tau=i$. Since \eqref{Phi_0} gives $\Phi_1(0)=-\pi^2/6$, we obtain 
$\Phi(0)=\Phi_1(0)+\Phi_2(0)=-2.1775860903\cdots$, numerically.

Here it is remarkable that the explicit formulas are known such that
\begin{align}
\begin{split}
&\Phi(0)=-\pi\log 2=-2.177586090303602\cdots,
\\
&q_2(i)=2^{1/4}\cdot e^{-\pi/24}=1.043298262644687\cdots,
\end{split}
\end{align}
as they should be.

For $x=\frac{1}{2}$ case, the formula \eqref{Phi2} says 
\begin{align}
\Phi_2\left(\frac{1}{2}\right)=0,
\end{align}
which can be understood because in the left hand side 
two terms of $\mu=m$ and $\mu=-m-1$ with common $\nu$ have the same magnitude with opposite sign. For this case $\Phi_1(\frac{1}{2})=0$ either.

Now for the case of $x=\frac{1}{3}$, we have
\begin{align}
\Phi_2\left(\frac{1}{3}\right)&=-2\pi\sum_{m=1}^\infty \log\left[\frac{(1+e^{-\pi(6m-1)})(1+e^{-\pi(6m-5)})}{(1+e^{-\pi(6m-3)})^2}\right]
\\
&=-0.2648049230\cdots,
\nonumber
\end{align}
while $\Phi_1(\frac{1}{3})=2\pi^2/3=6.5797362673\cdots$, obtained before.

\subsection{Relation with the normal product method}\quad

In the same book \cite{KKS}, Kurokawa, Kurihara, and Saito write
\begin{align}
\prod_{\mu, \nu\in{\bf Z}}{}' (\mu^2+\nu^2)&=4\pi^2 e^{-\pi/3}\prod_{m=1}^\infty (1-e^{-2\pi m})^4,
\end{align}
which can be rewritten by taking logarithm of both sides
\begin{align}
\sum_{\mu, \nu \in {\bf Z}}{}' \log(\mu^2+\nu^2)&=2\log(2\pi)-\frac{\pi}{3}+4\sum_{m=1}^\infty \log\left(1-e^{-2\pi m}\right),
\label{KKSlog}
\\
&=2\log(2\pi)-\frac{\pi}{3}+4\log\left[q_0(i)\right]
\nonumber \\
&=2.6210658518\cdots
\nonumber
\end{align}
where the prime in $\sum{}'$ implies to omit $\mu=\nu=0$ term. Here the infinite product $q_0(i)=0.9981290699\cdots$ is given by 
setting $\tau=i$ in 
\begin{align}
q_0(\tau)&=\prod_{m=1}^\infty (1-q^{2m}),\qquad(q=e^{\pi i\tau})
\\
&=e^{-\pi i\tau/12}\cdot\eta(\tau),
\nonumber 
\end{align}
which is another one of Jacobi's infinite products, and $\eta(\tau)$ defined by
\begin{align}
\eta(\tau)=q^{1/24}\prod_{m=1}^\infty (1-q^m),\qquad (q=e^{2\pi i\tau})
\end{align}
is the Dedekind $\eta$ function.

Their procedure, named as {\it normal product method}, is based on the equality
\begin{align}
\zeta_a(s)=\sum_{n=1}^\infty a_n^{-s}
&\quad\Longrightarrow\quad
-\zeta_a'(0)=\sum_{n=1}^\infty \log a_n
\\
&\quad\Longleftrightarrow\quad
\prod_{n=1}^\infty a_n=\exp\left(-\zeta_a'(0)\right),
\nonumber
\end{align}
under suitable assumptions, such as a regularity of the function $\zeta_a(s)$ near $s=0$. 

By the way, they write that their method does not work for $a_n=2^n$, or in general $K=\prod_{n=1}^\infty a^n,\ (a>0)$ does not exist.  
However we have
\begin{align}
&\log K=\log a\cdot\left(\sum_{n=1}^\infty n\right)
\\
&\Longrightarrow\quad\text{Pf}\left(\log K\right)=\log a\cdot\text{Pf}\left(\sum_{n=1}^\infty n\right)=-\frac{\log a}{12},
\nonumber
\end{align}
therefore $\log K$, or $K$ itself either, becomes finite by Ramanujan's finite part method.\\

We wish to show the above formula \eqref{KKSlog} can be derived also by Ramanujan's finite part method. 
Let us give an extension of \eqref{KKSlog} as a theorem.

\begin{theorem}\quad If $0<x<1$ and ${\rm Im}\ z_1>0,\ {\rm Im}\ z_2<0$, we have
\begin{align}
&{\rm Pf}\left(\sum_{\mu, \nu}\log\left[(x+\mu+\nu z_1)(x+\mu+\nu z_2)\right]\right)
\\
&=2\log\sin(\pi x)+2\log 2+\frac{\pi i(z_1-z_2)}{6}+ \log\Xi,
\nonumber
\end{align}
where $\Xi$ is given by
\begin{align}
\Xi&=\prod_{m=1}^\infty (1-e^{2\pi i(mz_1+x)})(1-e^{2\pi i(mz_1-x)})
\\
&\times\prod_{m=1}^\infty (1-e^{-2\pi i(mz_2+x)})(1-e^{-2\pi i(mz_2-x)}).
\nonumber
\end{align}
\end{theorem}

This theorem can be derived by similar manner in the previous subsection, by using the equality
\begin{align}
\sum_{\mu,\nu\in{\bf Z}}\frac{1}{x+\mu+\nu z}=\sum_\mu\frac{1}{x+\mu}+\sum_{n=1}^\infty\left(
\sum_\mu\left[\frac{1}{x+\mu+nz}+\frac{1}{x+\mu-nz}\right]\right),
\nonumber
\end{align}
which is integrated by $x$ with an appropriate integration constant, which will be determined later, such that 
\begin{align}
\sum_{\mu, \nu\in{\bf Z}}\log\left(x+\mu+\nu z\right)&=
\log\left(\sin(\pi x)\right)
\nonumber
\\
&+\sum_{n=1}^\infty \left(\log[\sin\pi(x+nz)]+\log[\sin\pi(x-nz)]\right).
\nonumber
\end{align}
Now for $n>0$ we can write
\begin{align}
\sin\left[\pi(x+nz)\right]=
\begin{cases}
&-\frac{e^{-i\pi(x+nz)}}{2i}\left(1-e^{+2\pi i(nz+x)}\right),\quad (\text{Im}\ z>0)
\\
\\
&+\frac{e^{+i\pi(x+nz)}}{2i}\left(1-e^{-2\pi i(nz+x)}\right),\quad (\text{Im}\ z<0)
\end{cases}
\end{align}
and
\begin{align}
\sin\left[\pi(x-nz)\right]=
\begin{cases}
&+\frac{e^{-i\pi(nz-x)}}{2i}\left(1-e^{+2\pi i(nz-x)}\right),\quad (\text{Im}\ z>0)
\\
\\
&-\frac{e^{+i\pi(nz-x)}}{2i}\left(1-e^{-2\pi i(nz-x)}\right),\quad (\text{Im}\ z<0)
\end{cases}
\end{align}
hence we have for $\text{Im}\ z>0$ 
\begin{align}
&\sum_{n=1}^\infty\left\{\log\sin[\pi(x+nz)]+\log\sin[\pi(x-nz)]\right\}
\\
&=
\sum_{n=1}^\infty \left[
-i\pi(x+nz)+i\pi(x-nz)+\log\left(\frac{-1}{2i}\right)+\log\left(\frac{1}{2i}\right)
\right]
\nonumber \\
&+\sum_{n=1}^\infty
\left[\log\left(1-e^{2\pi i(nz+x)}\right)+\log\left(1-e^{2\pi i(nz-x)}\right)
\right].
\nonumber
\end{align}
The right hand side is rewritten as
\begin{align}
&-2\pi iz\cdot\left(\sum_{n=1}^\infty n \right)-2\log 2\cdot\left(\sum_{n=1}^\infty 1\right)
\nonumber
\\
&\quad+
\sum_{n=1}^\infty \log\left[\left(1-e^{2\pi i(nz+x)}\right)\left(1-e^{2\pi i(nz-x)}\right)\right],
\nonumber
\end{align}
which becomes under $\text{Pf}$ symbol
\begin{align}
\frac{\pi iz}{6}+\log 2+\sum_{n=1}^\infty \log\left(1-e^{2\pi i(nz+x)}\right)\left(1-e^{2\pi i(nz-x)}\right),
\nonumber
\end{align}
because
\begin{align}
\text{Pf}\left(\sum_{n=1}^\infty n\right)=-\frac{1}{12},\qquad
\text{Pf}\left(\sum_{n=1}^\infty 1\right)=-\frac{1}{2},
\nonumber
\end{align}
which are derived before. Therefore in summary we have for $\text{Im}\ z>0$
\begin{align}
&\text{Pf}\left(\sum_{n=1}^\infty\left\{\log\sin[\pi(x+nz)]+\log\sin[\pi(x-nz)]\right\}\right)
\\
&=+\frac{\pi iz}{6}+\log 2+\sum_{n=1}^\infty \log\left(1-e^{+2\pi i(nz+x)}\right)\left(1-e^{+2\pi i(nz-x)}\right).
\nonumber
\end{align}

On the contrary for $\text{Im}\ z<0$ we obtain similarly under $\text{Pf}$ symbol
\begin{align}
&\text{Pf}\left(\sum_{n=1}^\infty\left\{\log\sin[\pi(x+nz)]+\log\sin[\pi(x-nz)]\right\}\right)
\\
&=-\frac{\pi iz}{6}+\log 2+\sum_{n=1}^\infty \log\left(1-e^{-2\pi i(nz+x)}\right)\left(1-e^{-2\pi i(nz-x)}\right).
\nonumber
\end{align}
Thus we obtain {\bf Theorem 4.9} by combining these two formulas for $\text{Im}\ z_1>0$ and $\text{Im}\ z_2<0$.\\

Now let us consider necessary modification when we take $x\rightarrow 0$ limit in the theorem. The prescription is such that 
in the first term
\begin{align}
"\text{replace}\quad 2\log\sin(\pi x) \quad\text{by}\quad 2\log\pi"
\nonumber
\end{align}
because in the formula
\begin{align}
\log\sin(\pi x)=\log(\pi x)+\sum_{m=1}^\infty\log\left(1-\frac{x^2}{m^2}\right),\qquad(|x|<1)
\end{align}
the term $\log x$ in the first of the right hand side, being the integration of $\frac{1}{x}$, coming from the first of the right hand side of
\begin{align}
\sum_\mu\frac{1}{x+\mu}=\frac{1}{x}+\sum_{m=1}^\infty \left(\frac{1}{m+x}-\frac{1}{m-x}\right),
\end{align}and under the symbol $\text{Pf}$ or $\sum_\mu{}'$ such term $\frac{1}{x}$ should be omitted in the case of $x\rightarrow 0$. 
In this way, we can recover \eqref{KKSlog} by gathering all for $z_1=i,\ z_2=-i$. \\

Let us give some examples for $0<x<1$ case. 

\noindent
{\bf (Example 4.7)}\quad For the case of $x=\frac{1}{2}$ and $z_1=i,\ z_2=-i$, we have
\begin{align}
&\text{Pf}\left(\sum_{\mu, \nu\in{\bf Z}}\log\left[\left(\mu+\frac{1}{2}\right)^2+\nu^2\right]\right)
\\
&\qquad=2\log 2-\frac{\pi}{3}+4\log\left[\prod_{m=1}^\infty\left(1+e^{-2\pi m}\right)\right],
\nonumber
\\
&\qquad=0.3465735902\cdots,
\nonumber
\end{align}
where the infinite product part is given by
\begin{align}
\prod_{m=1}^\infty\left(1+e^{-2\pi m}\right)=1.0018709431\cdots,
\end{align}
numerically. This is Jacobi's $q_1(\tau)$ defined by
\begin{align}
q_1(\tau)=\prod_{m=1}^\infty \left(1+q^{2m}\right),\qquad (q=e^{\pi i\tau})
\end{align}
at $\tau=i$. 
Such $q_1(\tau)$ can be expressed by the Dedekind $\eta$ function, by redefining $q=e^{2\pi i\tau}$,
\begin{align}
q_1(\tau)=\prod_{m=1}^\infty (1+q^m)=\prod_{m=1}^\infty\left(\frac{1-q^{2m}}{1-q^m}\right)=e^{-\pi i \tau/12}\cdot\frac{\eta(2\tau)}{\eta(\tau)}.
\end{align}

\noindent
{\bf (Example 4.8)}\quad For the case of $x=\frac{1}{3}$ and $z_1=i,\ z_2=-i$, we have
\begin{align}
&\text{Pf}\left(\sum_{\mu, \nu\in{\bf Z}}\log\left[\left(\mu+\frac{1}{3}\right)^2+\nu^2\right]\right)
\\
&\qquad=\log 3-\frac{\pi}{3}+2\log\left[\prod_{m=1}^\infty\left(1+e^{-2\pi m}+e^{-4\pi m}\right)\right]
\nonumber \\
&\qquad=0.0589054412\cdots,
\nonumber
\end{align}
where the infinite product part is given by
\begin{align}
\prod_{m=1}^\infty\left(1+e^{-2\pi m}+e^{-4\pi m}\right)&=
\prod_{m=1}^\infty \left(\frac{1-e^{-6\pi m}}{1-e^{-2\pi m}}\right)
\\
&=1.0018744304\cdots,
\nonumber
\end{align}
numerically. And the right hand side is expressed by
\begin{align}
e^{-\pi i\tau/6}\cdot\frac{\eta(3\tau)}{\eta(\tau)}, \qquad (q=e^{2\pi i\tau})
\end{align}
with $\tau=i$. 

\section{Concluding remarks}
\setcounter{equation}{0}
Thus far the Ramanujan's finite part method for getting sums of divergent series, is outlined from its formulation by Euler-Maclaurin expansion 
to various examples of application (\S 2). 
Then expressions of various constants are derived in terms of Bernoulli numbers, such as the Riemann $\zeta$ function itself, the Euler constant, 
the Glaisher-Kinkelin constant, and the Stieltjes constants (\S 3). 
In the last section (\S 4) many examples such as Lerch's formula, Eisenstein sums are re-interpreted by Ramanujan's finite part method. 
In addition, the Kronecker's limit formulas of the first and the second kinds are extended to have new parameter $x$, 
and various examples are discussed. 
Here the author owes a lot to Weil, because such possibility and effectiveness of variable $x$ is inspired by his wonderful book 
\cite{Weil_EK}. \\

In this final section, we wish to remark on some topics which are missed in the main body text. \\

\noindent
{\bf (1)}\quad According to Weil, the Hurwitz zeta function $\zeta(s, x)$, which he writes $H(x, s)$ instead, satisfies a 
difference equation, the equation (18) in chapter VII of \cite{Weil_EK},
\begin{align}
&H(x+1, s)=H(x, s)-\frac{1}{x^s}
\\
&\Longleftrightarrow\quad
\zeta(s,x+1)=\zeta(s,x)-\frac{1}{x^s}..
\nonumber
\end{align}
This can be solved by Euler-Maclaurin expansion, similarly as in \S 2.1 of the present paper. 
The solution is given by 
\begin{align}
\zeta(s,x)&=H(x, s)=\text{Pf}\left(\sum_{n=0}^\infty\frac{1}{(n+x)^s}\right)
\label{HurwitzZeta}
\\
&=\frac{1}{(s-1)\cdot x^{s-1}}+\frac{1}{2\cdot x^s}+\sum_{m=1}^\infty (-1)^{m-1}\frac{B_m}{(2m)!}\cdot\frac{(s)_{2m-1}}{x^{s+2m-1}},
\nonumber
\end{align}
where the integration constant is determined at $x=1$. Because when $x=1$ Hurwitz $\zeta$ function becomes Riemann $\zeta$ function: 
$\zeta(s,1)=\zeta(s)$, the expression of which is given by \eqref{zeta_exp}, and it should be compared with \eqref{HurwitzZeta} above.

Now let us introduce the alternating Hurwitz $\zeta$ function by
\begin{align}
\zeta_F(s,x)=\sum_{n=0}^\infty\frac{(-1)^n}{(n+x)^s},
\end{align}
which becomes $\zeta_F(s)=\zeta_F(s, 1)$ when $x=1$. 
Then this function can be expressed by using ordinary Hurwitz $\zeta$'s, such that
\begin{align}
\zeta_F(s,x)=\zeta(s,x)-2^{1-s}\cdot\zeta\left(s, (x+1)/2 \right),
\label{F2Bx}
\end{align}
which is an analogue of \eqref{F2B}, being confirmed by substituting $x=1$, 
\begin{align}
\zeta_F(s,1)=\zeta(s, 1)-2^{1-s}\cdot\zeta(s, 1)
=\left(1-2^{1-s}\right)\cdot\zeta(s),
\nonumber
\end{align}
and \eqref{F2Bx} can be derived easily.

Here let us give a simple example of consequeces from the above relations. The Catalan constant $G$ of \eqref{Catalan} is rewritten by
\begin{align}
G&=\sum_{n=0}^\infty \frac{(-1)^n}{(2n+1)^2}
=\frac{1}{4}\sum_{n=0}^\infty \frac{(-1)^n}{(n+\frac{1}{2})^2}=\frac{1}{4}\cdot \zeta_F\left(2,\ \frac{1}{2}\right)
\\
&=\frac{1}{4}\cdot\zeta\left(2,\ \frac{1}{2}\right)-\frac{1}{8}\cdot\zeta\left(2,\ \frac{3}{4}\right),
\nonumber
\end{align}
in terms of Hurwitz $\zeta$ functions. In this way, it is found that the Catalan constant $G$ is expressed by Bernoulli numbers. 
In fact, since
\begin{align}
\zeta(2, x)=\frac{1}{x}+\frac{1}{2x^2}+\sum_{m=1}^\infty (-1)^{m-1}\frac{B_m}{x^{2m+1}},
\label{Hurwitz_exp}
\end{align}
we obtain 
\begin{align}
G=\frac{1}{3}+\frac{7}{18}+\sum_{m=1}^\infty (-1)^m B_m\cdot\frac{2^{2m-1}(2^{2m}-1)}{3^{2m+1}}.
\end{align}
The series in the right hand side unfortunately  have an ill-behavior for numerical convergence, though the left hand side is known finite. 
Such property is caused by the ill-behavior of \eqref{Hurwitz_exp} for $0<x<1$. To avoid this we may shift $x\rightarrow \tilde{x}=x+k$ 
with some integer $k$ satisfying $x+k>1$ and use the equality
\begin{align}
\zeta(s, x)=\sum_{n=0}^{k-1} \frac{1}{(x+n)^s}+\zeta(s, \tilde{x}=x+k),
\end{align}
and apply the same procedure for $\zeta(s, \tilde{x})$. However we do not repeat it here. \\

\noindent
{\bf (2)}\quad According to Candelpergher \cite{Candelpergher}, Euler-Maclaurin expansion of two variables is given by solving the  
difference equation, analogously for one variable, 
\begin{align}
&S(x, y)-S(x-1, y)-S(x, y-1)+S(x-1, y-1)=f(x,y)
\\
&\Longrightarrow\quad
S(x, y)=\frac{1}{(1-e^{-D_x})(1-e^{-D_y})}\ f(x,y),
\nonumber
\end{align}
in formal expression. The subsequent procedure can be performed in the same manner as in \S 2.  
However we have not employed this approach to treat Kronecker's formulas in \S 4, although they involve double sums also. 
There exists another kind of problems which need not such multi-variables Euler-Maclaurin expansion.

Let us consider a special three dimensional sum, an analogue of Hurwitz $\zeta$ function, such as
\begin{align}
\zeta_3(s, x)=\sum_{l,m,n=0}^\infty \frac{1}{(x+l+m+n)^s},\qquad (x>0)
\end{align}
which can be rewritten, because of its symmetry, by
\begin{align}
\zeta_3(s, x)=\sum_{N=0}^\infty \frac{d_3(N)}{(x+N)^s},\qquad d_3(N)=\frac{1}{2}(N+1)(N+2),
\end{align}
where the three dimensional degeneracy $d_3(N)$ can be written as
\begin{align}
d_3(N)=\frac{1}{2}\ (N+x)^2-\frac{2x-3}{2}\ (N+x)+\frac{(x-1)(x-2)}{2},
\end{align}
which gives
\begin{align}
\zeta_3(s, x)&=\frac{1}{2}\ \zeta(s-2, x)-\frac{2x-3}{2}\ \zeta(s-1, x)
\label{zeta3}
\\
&+\frac{(x-1)(x-2)}{2}\ \zeta(s,x),
\nonumber
\end{align}
in terms of Hurwitz $\zeta$ functions. 

The formula \eqref{zeta3} implies that the convergence condition for $\zeta_3(s, x)$ is given by $s>3$ and $x>0$. 
Therefore for the special case of $x=1$, our $\zeta_3(s, 1)$ is given by two Riemann $\zeta$ functions
\begin{align}
\zeta_3(s, 1)=\frac{1}{2}\left(\zeta(s-2)+\zeta(s-1)\right). 
\end{align}

In conclusion, due to the special symmetry of $N=l+m+n$, our $\zeta_3$ reduces to the problem of one dimensional $\zeta$ functions. 
And for cases of $s$ being out of the convergence region, we can put $\text{Pf}$ symbol and get finite values as discussed in this paper. 
By setting $s=3,\ x=1$ we have
\begin{align}
\zeta_3(3, 1)&=\text{Pf}\left(\ \sum_{l,m,n=0}^\infty\frac{1}{(1+l+m+n)^3}\right)
\\
&=\frac{1}{2}\left[ \text{Pf}\left( \zeta(1)+\zeta(2) \right)\right]=\frac{1}{2}\left(\gamma+\frac{\pi^2}{6}\right),
\nonumber
\end{align}
for an example.\\

\noindent
{\bf (3)}\quad The author did some numerical experiments for $p$-variables $Z_p(s)$ functions such as ($p=3$)
\begin{align}
\begin{split}
&Z_3^\text{(S)}(s)=\sum_{\lambda, \mu, \nu \in {\bf Z}} {}'\frac{1}{(\lambda^2+\mu^2+\nu^2)^s},\quad
\\
&Z_{3}^\text{(A)}(s)=\sum_{\lambda, \mu, \nu \in \bf{Z}} {}'\frac{(-1)^{\lambda+\mu+\nu}}{(\lambda^2+\mu^2+\nu^2)^s},
\end{split}
\end{align}
and found the critical value of $s$ is $s_c=1.5$, {\it i.e.}, $Z_3^\text{(S)}(s_c)$ diverges slowly (logarithmic divergence), 
and $Z_3^\text{(A)}(s_c)$ converges to a finite value.   
About the former type functions it is found by Epstein \cite{Epstein} that the critical value for $p$-variables $Z_p^\text{(S)}(s)$ 
is given by $s_c=\frac{p}{2}$ in agreement with experiments. A functional equation relating $s$ and $\frac{p}{2}-s$, analogous to Riemann's one, 
is also derived by Epstein \cite{Epstein} for more general (associated with a quadratic form) $Z_p(s)$ functions; 
see also Siegel \cite{Siegel} and Chowla-Selberg \cite{CS}. 

Since the above type of symmetric $Z_p^\text{(S)}(s)$ functions have a {\it self-dual} functional equation, 
it reminds us of the work by Kramers and Wannier \cite{Kramers} in the theory of two dimensional Ising model. 
In 1941 Kramers and Wannier found that the partition function satisfies a functional equation, called {\it Kramers-Wannier duality},  
between two (high and low) temperatures, and it can determine the critical temperature $T_c$ of the phase transition. 
We can expect therefore that the Epstein's $Z_p(s)$ function is waiting for another Onsager \cite{Onsager} 
who found in 1944 the exact formula of the partition function itself.

\end{document}